\documentclass[11pt]{article}
\usepackage{cite}
\usepackage{enumitem}
 \usepackage{amsfonts}
\usepackage{amsmath}
\usepackage{amsthm}
\usepackage{amssymb}
\usepackage{amscd}
\newtheorem{definition}{Definition}[section]
\newtheorem{theorem}{Theorem}[section]

\newtheorem{lemma}{Lemma}[section]
\newtheorem{proposition}{Proposition}[section]
\newtheorem{remark}{Remark}[section]
\newtheorem{example}{Example}[section]

\newcommand{\R}{\mathbb{R}}
\newcommand{\N}{\mathbb{N}}

\newcommand{\pzY}{\wp_0(Y)}
\newcommand{\pzcY}{\wp_{0C}(Y)}
\newcommand{\inv}{\operatorname{int}}
\newcommand{\cl}{\operatorname{cl}}
\newcommand{\co}{\operatorname{co}}
\newcommand{\dom}{\operatorname{dom}}
\newcommand{\WMin}{\operatorname{WMin}}
\newcommand{\Min}{\operatorname{Min}}

\newcommand{\dch}{d^{H}_{C}}

\begin{document}
\title{{Cone sequential compactness, weak minimal point sets, and
		applications to set optimization problems}}
\author{{Yu Han \footnote{Corresponding author,  E-mail: hanyumath@163.com} }\\
{\small\it School of Statistics and Data Science, Jiangxi University of Finance and Economics, }\\
{\small\it  Nanchang, Jiangxi 330013,  China} }
\date{}
\maketitle
\vspace*{-9mm}
\begin{center}
\begin{minipage}{6.2in}
{\bf Abstract.} Durea and Florea introduced the notion of cone sequential compactness of a set
(J.~Optim.\ Theory Appl.\  2024;200:1286--1308). Continuing their investigation, we prove that the weak minimal point set of a cone
sequentially compact set is nonempty, cone sequentially compact, and generates the whole set, in the sense that every point is
cone-dominated by some weak minimal point. Using this domination
property, we show that the weak minimal point set mapping is Lipschitz
continuous with optimal constant one with respect to the cone Hausdorff
distance, and that its parametrized version is cone
upper semicontinuous. We also establish a set-valued image invariance
theorem, a scalarization characterization of cone sequential compactness via
the Gerstewitz function, a Lindel\"of-type sufficient condition for cone
compactness, and Lipschitz-type stability estimates for the nonlinear scalarization
functional. As applications to set optimization, we construct a gap function
with an exact asymptotic error bound, prove the existence, compactness
and perturbation stability of the approximate weak solutions, and
establish a set-valued Ekeland variational principle, which yields
the existence of approximate weak solutions and efficient points with
respect to a partial order induced by the scalarization functional.
  \\ \ \\
{\bf Keywords:} Cone sequential compactness; Set
optimization problem; Nonlinear scalarizing function; Weak
minimal point set; Ekeland variational principle
\\ \ \\
{\bf AMS Subject Classifications:}  49J53; 54C60;
 90C29 

\end{minipage}
\end{center}
\section{Introduction}
Cone compactness is one of the fundamental compactness-type notions of vector and set optimization. It was first introduced by Hartley \cite{hartley1978}
in the study of the existence of Pareto minimal points, and the variant
proposed by Luc \cite{luc1989} has become the standard one. Cone compactness plays a central role in existence results, in scalarization theory and in the stability analysis of solution sets of vector and set optimization
problems; see, e.g., \cite{luc1989,gopfert2003,khan2015,jahn2004,HanLi,
	hernandez2007,Han2019} and the references therein.

Recently, Durea and Florea \cite{durea2024} introduced such a
notion: a nonempty set $A$ in a normed space $Y$ ordered by a closed convex
pointed cone $C$ is called $C$-sequentially compact if every sequence in $A$
admits a subsequence which, after subtracting suitable elements of $C$,
converges to an element of $A$. Every $C$-compact set is $C$-sequentially
compact, while the converse holds for separable sets \cite{durea2024}; these
authors applied the new notion to the study of set-equilibrium problems. In
\cite{han2025}, the author obtained several characterizations of cone
sequential compactness and established, through this notion, a
Weierstrass-type theorem, a separation theorem for convex sets and an
equivalent sequential characterization of the cone upper semicontinuity of
set-valued mappings; these results were applied to the connectedness and
arcwise connectedness of the solution sets of set optimization problems. The
stability of cone compactness through mappings, a conic version of the Ky
Fan lemma, the stability of a cone-Lipschitz property under subtraction and
the behaviour of minimal points in the presence of conic topological
properties were investigated by Durea and Florea \cite{durea2025}, who
proved, in particular, that the image of a $C$-sequentially compact set
under a $(C,K)$-monotone and $K$-lower continuous single-valued mapping is
$K$-sequentially compact.
For a
$C$-sequentially compact set $A$, it is known that the weak minimal point
set is nonempty \cite{han2025}, but its finer structure---and, in
particular, its behaviour when $A$ is perturbed---had not been investigated.
The main
purpose of the present paper is to close this gap. Our contribution is
twofold.

First, we continue the investigation of the structural and stability
properties of cone sequentially compact sets. We show that the invariance
result of \cite{durea2025} admits a set-valued counterpart: the image of a
cone sequentially compact set under a cone upper semicontinuous and cone
monotone set-valued mapping with cone sequentially compact values is cone
sequentially compact (Theorem \ref{thm:image}). We prove that the weak minimal point set of a
cone sequentially compact set is nonempty and cone sequentially compact
(Theorem \ref{thm:wmin}), and we establish a saturation theorem: every cone
sequentially compact set is $C$-generated by its weak minimal points, in the
sense that $A+C=\WMin(A,C)+C$ (Theorem \ref{thm:wmin-saturation});
equivalently, every point of $A$ is $C$-dominated by some weak minimal
point. This domination property, a weak-minimal version of the classical
domination property of vector optimization \cite{luc1989}, is the key to two
new stability results: the weak minimal point set mapping
$A\mapsto\WMin(A,C)$ is $1$-Lipschitz with respect to the cone Hausdorff
distance (Theorem \ref{thm:wmin-stability}), and the parametrized weak
minimal point set mapping is cone upper semicontinuous under the cone
continuity of the data (Theorem \ref{thm:wmin-parametric}).
We also prove that cone sequential compactness is preserved by finite
unions, products and cone convex combinations (Propositions
\ref{prop:union}, \ref{prop:product} and \ref{prop:convexhull}), thereby
extending the convex hull stability results of \cite{durea2025}, and that
every $C$-decreasing sequence in a cone sequentially compact set admits a
cone sequential limit which is a lower bound of the whole sequence
(Proposition \ref{prop:decreasing}); we give a scalarization
characterization of cone sequential compactness by means of the Gerstewitz
function (Theorem \ref{thm:scalarization}); and we provide a new sufficient
condition of Lindel\"of type under which a cone sequentially compact set is
cone compact (Theorem \ref{thm:lindelof}), which generalizes the
separability criterion of \cite{durea2024} to general topological vector
spaces. Moreover, for the nonlinear scalarization functional $G_{e}$ we
prove a lower semicontinuity result (Lemma \ref{lem:lsc}), a Lipschitz-type
stability estimate with respect to the cone Hausdorff distance (Theorems
\ref{thm:lipschitz} and \ref{thm:lipschitz2}), and a parametrized
Weierstrass-type theorem ensuring the lower semicontinuity of the
corresponding value function (Theorem \ref{thm:param-weierstrass}).

Second, we present several applications to set optimization problems. Under
the standing assumptions that the constraint set is compact and the
objective set-valued mapping is cone continuous with cone sequentially
compact values, we construct a gap function for the problem, study its basic
properties and derive an exact asymptotic error bound (Theorems
\ref{thm:gap} and \ref{thm:errorbound}); we prove the existence and
compactness of the approximate weak $l$-minimal solution sets (Theorem
\ref{thm:wl-existence}) and their stability under strict perturbations
(Theorem \ref{thm:perturbation}). Finally, we establish a set-valued
Ekeland variational principle (Theorem \ref{thm:evp}) in which the
perturbation term acts in a fixed direction $e\in-\inv C$, scaled by the
metric distance, and whose assumptions involve only the cone upper
semicontinuity of the objective and the cone sequential compactness of its
values; it yields the existence of approximate weak $l$-minimal solutions
over closed bounded constraint sets (Theorem \ref{thm:approx}) and the
existence of efficient points with respect to a partial order induced by the
scalarization functional (Theorem \ref{thm:efficient}). Set-valued variants of the Ekeland variational principle have
been studied by many authors; see, e.g.,
\cite{ha2005,khanh2011,qiu2013,tammer1992,chen2005} and the references
therein. Our version is obtained by scalarizing the objective set-valued
mapping through the functional $G_{e}$, in the spirit of \cite{han2025}.

The rest of the paper is organized as follows. Section \ref{sec:prelim}
collects the notation, definitions and auxiliary results needed throughout.
Section \ref{sec:properties} is devoted to the structural and scalarization
properties of cone sequentially compact sets. In Section
\ref{sec:applications}, we study the weak minimal point sets and their
stability, and we then present the applications to set optimization
problems.

\section{Preliminaries}\label{sec:prelim}

Throughout this paper, let $X$ and $Y$ be two normed vector spaces with
$Y\neq\{0\}$. The space
$Y$ carries the topology generated by the metric $\rho(x,y)=\|x-y\|$. Let \(B_Y\) denote the closed unit ball of \(Y\), and let \(B_Y^\circ\) denote the open unit ball of \(Y\). The distance between a point $y\in Y$ and a set $A\subseteq Y$ is
denoted by $d(y,A)=\inf_{a\in A}\|y-a\|$. Assume that $C\subseteq Y$ is a
closed convex pointed cone with nonempty interior, i.e., $C+C\subseteq C$,
$\lambda C\subseteq C$ for all $\lambda\ge 0$, $C\cap(-C)=\{0\}$ and
${\mathop{\rm int}} C\neq\emptyset$. The cone $C$ induces a partial order on $Y$ as follows:
for $a,b\in Y$,
\[
a\leq_{C}b \ :\Longleftrightarrow\ b-a\in C.
\]
Let $Y^{*}$ be the topological dual space of $Y$, and let $C^{*}$ be the dual
cone of $C$ defined by
$$
C^{*}=\{f\in Y^{*}: f(c)\ge 0,\ \forall c\in C\}.
$$
Let $\pzY$ be the family of all nonempty subsets of $Y$ and let $\pzcY$ be the
family of all nonempty $C$-proper subsets of $Y$. For a set $A\subseteq Y$,
${\mathop{\rm int}}  A$, $\cl A$ and $\partial A$ denote the interior, the closure and the
boundary of $A$, respectively.

\begin{definition}[see \cite{luc1989,durea2024}]
	A nonempty set $A\subseteq Y$ is called
	\begin{itemize}
		\item[(i)] $C$-proper if $A+C\neq Y$;
		\item[(ii)] $C$-convex if $A+C$ is a convex set;
		\item[(iii)] $C$-closed if $A+C$ is a closed set;
		\item[(iv)] $C$-bounded if for every neighborhood $U$ of zero in $Y$ there
		exists $t>0$ such that $A\subseteq tU+C$;
		\item[(v)] $C$-compact if any cover of $A$ of the form $\{U_{\alpha}+C:
		U_{\alpha}\ \text{are open sets}\}$ admits a finite subcover;
		\item[(vi)] $C$-sequentially compact if for any sequence
		$\{a_{n}\}_{n\in\N}\subseteq A$, there exists a sequence
		$\{c_{n}\}_{n\in\N}\subseteq C$ such that there exist $a_{0}\in A$ and a
		subsequence $\{a_{n_{k}}-c_{n_{k}}\}_{k\in\N}$ of
		$\{a_{n}-c_{n}\}_{n\in\N}$ satisfying $a_{n_{k}}-c_{n_{k}}\to a_{0}$.
	\end{itemize}
\end{definition}

\begin{remark}\label{rem:basic-facts}
	The following facts will be used repeatedly (see \cite{durea2024,han2025}).
	\begin{itemize}
		\item[(a)] Every $C$-sequentially compact set is $C$-closed and $C$-bounded
		\cite[Remark 3.1]{han2025}. Moreover, every $C$-bounded set is $C$-proper
		\cite[Remark 2.2]{han2025}.
		\item[(b)] Every $C$-compact set is $C$-sequentially compact. Conversely, if
		$A$ is $C$-sequentially compact and separable, then $A$ is $C$-compact
		\cite[Theorems 2.7 and 2.11]{durea2024}; see also \cite[Remark 3.2]{han2025}.
		\item[(c)] If $A$ is $C$-sequentially compact and $C$ is separable, then $A$
		is separable, and hence $C$-compact \cite[Proposition 2.10 and
		Corollary 2.13]{durea2024}.
	\end{itemize}
\end{remark}

For $A,B\in\pzY$, the lower set less relation and the strict lower set less
relation are defined, respectively, by
$$
A\leq^{l} B\ \Longleftrightarrow\ B\subseteq A+C,
\qquad
A\ll^{l} B\ \Longleftrightarrow\ B\subseteq A+\inv C .
$$
Let $e\in-\inv C$. For $\varepsilon\ge 0$, the $\varepsilon$-versions of the
above relations are defined, respectively, by
$$
A\leq_{\varepsilon}^{l} B\ \Longleftrightarrow\ B\subseteq A+C-\varepsilon e,
\qquad
A\ll_{\varepsilon}^{l} B\ \Longleftrightarrow\ B\subseteq A+\inv C-\varepsilon e.
$$

\begin{definition}[see \cite{gopfert2003}]\label{def:semicontinuity}
	Let $\Phi:X\rightrightarrows Y$ be a set-valued mapping. Then $\Phi$ is said
	to be
	\begin{itemize}
		\item[(i)] $C$-upper semicontinuous ($C$-u.s.c.) at $x_{0}\in X$ if, for any
		open set $V\subseteq Y$ with $\Phi(x_{0})\subseteq V$, there exists a
		neighborhood $U$ of $x_{0}$ such that $\Phi(u)\subseteq V+C$ for every
		$u\in U$;
		\item[(ii)] $C$-lower semicontinuous ($C$-l.s.c.) at $x_{0}\in X$ if, for any
		open set $V\subseteq Y$ with $\Phi(x_{0})\cap V\neq\emptyset$, there exists
		a neighborhood $U$ of $x_{0}$ such that $\Phi(u)\cap(V-C)\neq\emptyset$ for
		every $u\in U$.
	\end{itemize}
	We say that $\Phi$ is $C$-u.s.c. ($C$-l.s.c.) on $X$ if it is $C$-u.s.c.\
	($C$-l.s.c.) at each point of $X$. We say that $\Phi$ is $C$-continuous on
	$X$ if it is both $C$-u.s.c.\ and $C$-l.s.c.\ on $X$.
\end{definition}

The following lemma collects the properties of the Gerstewitz
(nonconvex separation) function, which is one of the main tools of the paper.

\begin{definition}[see \cite{gopfert2003,gerstewitz1983}]\label{def:gerstewitz}
	Let $a\in Y$ and $e\in-\inv C$. The Gerstewitz function
	$\varphi_{e,a}:Y\to\R$ is defined by
	$$
	\varphi_{e,a}(y)=\min\{t\in\R:y\in te+a+C\},\qquad \forall y\in Y.
	$$
	Replacing $a$ by a nonempty set $A\subseteq Y$, we obtain the function
	$\varphi_{e,A}:Y\to\R\cup\{-\infty\}$ defined by
	$$
	\varphi_{e,A}(y)=\inf\{t\in\R:y\in te+A+C\},\qquad \forall y\in Y.
	$$
\end{definition}

\begin{lemma}[see {\cite[Lemma 4.2]{han2025}}]\label{lem:varphi-properties}
	Let $r\in\R$, $y\in Y$ and $A\in\pzcY$. Then the following statements hold:
	\begin{itemize}
		\item[(i)] $\varphi_{e,A}(y)<r\ \Longleftrightarrow\ y\in re+A+\inv C$;
		\item[(ii)] $\varphi_{e,A}(y)\le r\ \Longleftrightarrow\ y\in re+\cl(A+C)$;
		\item[(iii)] $A$ is $C$-proper if and only if $\varphi_{e,A}(y)>-\infty$ for
		every $y\in Y$.
	\end{itemize}
\end{lemma}

\begin{definition}[see \cite{hernandez2007}]\label{def:Ge}
	Define the function $G_{e}:\pzcY\times\pzcY\to\R\cup\{-\infty,+\infty\}$ by
	$$
	G_{e}(A,B)=\sup_{b\in B}\varphi_{e,A}(b),\qquad
	\forall (A,B)\in\pzcY\times\pzcY .
	$$
\end{definition}

\begin{lemma}[see {\cite{hernandez2007}}, {\cite[Remark 4.1 and Lemmas 4.2, 4.3]{han2025}}, {\cite{HanDD}}]\label{lem:Ge-basic}
	Let $A\in\pzcY$, $B\in\pzY$ and $r\in\R$. Then the following statements hold:
	\begin{itemize}
		\item[(i)] if $B\subseteq re+A+C$, then $G_{e}(A,B)\le r$; conversely, if
		$A$ is $C$-closed and $G_{e}(A,B)\le r$, then $B\subseteq re+A+C$;
		\item[(ii)] if $A$ is  $C$-closed or $C$-bounded, then $G_{e}(A,A)=0$;
		\item[(iii)] if $A$ is $C$-proper and $B$ is $C$-bounded, then
		$-\infty<G_{e}(A,B)<+\infty$.
	\end{itemize}
\end{lemma}

\begin{lemma}[see {\cite[Proposition 4.1]{han2025}}]\label{lem:strict}
	Let $A\in\pzcY$, $B\in\pzY$ and $r\in\R$. Then:
	\begin{itemize}
		\item[(i)] if $G_{e}(A,B)<r$, then $B\subseteq re+A+\inv C$;
		\item[(ii)] if $B$ is $C$-sequentially compact and $B\subseteq re+A+\inv C$,
		then $G_{e}(A,B)<r$.
	\end{itemize}
\end{lemma}

\begin{lemma}  [see {\cite[Proposition 3.2]{Han2020AA}}] \label{lem:triangle}
	If $A$, $B$  and $D$  are nonempty and $C$-bounded, then
	$$
	G_{e}(A,B)\le G_{e}(A,D)+G_{e}(D,B).
	$$
\end{lemma}

\begin{lemma}[see {\cite[Lemma 4.4]{Han2020AA}}]  \label{lem:sum-nonnegative}
	Suppose that 	$A$ and  $B$     are nonempty and $C$-bounded. Then
	$$		G_{e}(A,B)+G_{e}(B,A)\ge 0.	$$
\end{lemma}

\begin{lemma}[see {\cite[Theorem 3.1]{han2025}}]\label{lem:seq-usc}
	Let $\Phi:X\rightrightarrows Y$ be a set-valued mapping and let $x_{0}\in X$. 
	Assume that  $\Phi(x_{0})$ is nonempty and $C$-sequentially compact. Then $\Phi$ is
	$C$-u.s.c.\ at $x_{0}$ if and only if for any sequence $\{x_{n}\}_{n\in\N}
	\subseteq X$ with $x_{n}\to x_{0}$ and any $y_{n}\in\Phi(x_{n})$, there
	exists a sequence $\{c_{n}\}_{n\in\N}\subseteq C$ such that there exist
	$y_{0}\in\Phi(x_{0})$ and a subsequence $\{y_{n_{k}}-c_{n_{k}}\}_{k\in\N}$
	of $\{y_{n}-c_{n}\}_{n\in\N}$ satisfying $y_{n_{k}}-c_{n_{k}}\to y_{0}$.
\end{lemma}

\begin{lemma}[see {\cite[Proposition 3.5]{han2025}}]\label{lem:weierstrass}
	Let $f:Y\to\R$ be a monotonic function on $Y$ with respect to $C$, i.e.,
	$f(y_{1})\le f(y_{2})$ for any $y_{1},y_{2}\in Y$ with $y_{1}\le_{C} y_{2}$.
	Assume that $A\subseteq Y$ is $C$-sequentially compact and that $f$ is lower
	semicontinuous on $A$. Then there exists $a_{0}\in A$ such that
	$f(a_{0})=\inf_{x\in A}f(x)$.
\end{lemma}

\begin{lemma}[see {\cite[Theorem 4.1]{han2025}}]\label{lem:xi-continuous}
	Let $\Lambda_{1}$ and $\Lambda_{2}$ be two normed vector spaces, and let
	$A:\Lambda_{1}\rightrightarrows Y$ and $B:\Lambda_{2}\rightrightarrows Y$ be
	two set-valued mappings. If $A(\cdot)$ and $B(\cdot)$ are $C$-continuous with
	nonempty $C$-sequentially compact values, then the function
	$\xi:\Lambda_{1}\times\Lambda_{2}\to\R$ defined by
	\[
	\xi(\lambda,u)=G_{e}(A(\lambda),B(u)),\qquad
	\forall (\lambda,u)\in\Lambda_{1}\times\Lambda_{2},
	\]
	is continuous on $\Lambda_{1}\times\Lambda_{2}$.
\end{lemma}

Finally, we introduce a Hausdorff-type distance with respect to the cone $C$.

\begin{definition}\label{def:cone-hausdorff}
	For nonempty sets $B,D\subseteq Y$, the cone Hausdorff distance between $B$
	and $D$ is defined by
	\begin{equation}\label{eq:cone-hausdorff}
		\dch(B,D)=\max\Big\{\sup_{b\in B}\inf_{\substack{d\in D\\ c\in C}}
		\|b-d-c\|,\ \sup_{d\in D}\inf_{\substack{b\in B\\ c\in C}}\|d-b-c\|\Big\}.
	\end{equation}
\end{definition}

Note that $\dch(B,D)\in[0,+\infty]$ for all nonempty $B,D\subseteq Y$, and
that $\dch(B,D)=0$ if and only if $B\subseteq\cl(D+C)$ and
$D\subseteq\cl(B+C)$.

  \section{Properties of cone sequentially compact sets}
  \label{sec:properties}

  The following result is a set-valued counterpart of the invariance result
  obtained by Durea and Florea for single-valued mappings
  \cite[Proposition 2.5]{durea2025}.
  
  \begin{theorem}\label{thm:image}
  	Let $X$ and $Y$ be two normed vector spaces, let $K\subseteq X$ be a closed
  	convex pointed cone, and let $A\subseteq X$ be nonempty and $K$-sequentially
  	compact. Let $\Phi:X\rightrightarrows Y$ be
  	a set-valued mapping with nonempty values. Assume that:
  	\begin{itemize}
  		\item[(i)] $\Phi(x)$ is $C$-sequentially compact for every $x\in A$;
  		\item[(ii)] $\Phi$ is $C$-u.s.c.\ on $A$;
  		\item[(iii)] $\Phi$ is $(K,C)$-monotone in the following sense: for any
  		$x_{1},x_{2}\in X$ with $x_{1}\le_{K}x_{2}$, one has
  		$\Phi(x_{2})\subseteq\Phi(x_{1})+C$.
  	\end{itemize}
  	Then the image set
  	\begin{equation}\label{eq:image-set}
  		\Phi(A):=\bigcup_{x\in A}\Phi(x)
  	\end{equation}
  	is $C$-sequentially compact.
  \end{theorem}
  
  \begin{proof}
  	Let $\{y_{n}\}_{n\in\N}\subseteq\Phi(A)$ be an arbitrary sequence. By
  	\eqref{eq:image-set}, for every $n\in\N$ there exists $x_{n}\in A$ such that
  	\begin{equation}\label{eq:image-pick}
  		y_{n}\in\Phi(x_{n}).
  	\end{equation}
  	Since $A$ is $K$-sequentially compact, there exist a sequence
  	$\{v_{n}\}_{n\in\N}\subseteq K$, a point $x_{0}\in A$ and a subsequence
  	(which, after relabeling, we denote by the same symbols) such that
  	\begin{equation}\label{eq:image-conv}
  		x_{n}-v_{n}\to x_{0}.
  	\end{equation}
  	Since $v_{n}\in K$, we have $x_{n}-v_{n}\le_{K}x_{n}$. By the $(K,C)$-monotonicity of $\Phi$, we get
  	$\Phi(x_{n})\subseteq\Phi(x_{n}-v_{n})+C$, which together with
  	\eqref{eq:image-pick} implies that there exist $z_{n}\in\Phi(x_{n}-v_{n})$
  	and $d_{n}\in C$ such that
  	\begin{equation}\label{eq:image-split}
  		y_{n}=z_{n}+d_{n}.
  	\end{equation}
  	
  	For every $k\in\N$, the set $V_{k}:=\Phi(x_{0})+\tfrac{1}{k}B^{\circ}_{Y}$ is open and
  	satisfies $\Phi(x_{0})\subseteq V_{k}$. Hence,      it follows from      the $C$-upper semicontinuity of $\Phi$ at $x_{0}$  that  there exists a neighborhood
  	$U_{k}$ of $x_{0}$ such that
  	\begin{equation}\label{eq:image-usc}
  		\Phi(u)\subseteq V_{k}+C=\Phi(x_{0})+\tfrac{1}{k}B^{\circ}_{Y}+C,
  		\qquad \forall u\in U_{k}.
  	\end{equation}
  	Since $x_{n}-v_{n}\to x_{0}$ and every $U_{k}$ is a neighborhood of $x_{0}$,
  	for each $k\in\N$ there exists $N_{k}\in\N$ such that $x_{m}-v_{m}\in U_{k}$
  	for all $m\ge N_{k}$. Passing to a diagonal subsequence (i.e., choosing
  	$n_{k}\ge\max\{n_{k-1}+1,N_{k}\}$) and relabeling, we may assume that
  	\begin{equation}\label{eq:image-inside}
  		x_{n}-v_{n}\in U_{n},\qquad \forall n\in\N.
  	\end{equation}
  	Combining \eqref{eq:image-usc} and \eqref{eq:image-inside} with
  	$z_{n}\in\Phi(x_{n}-v_{n})$, we get
  	$z_{n}\in\Phi(x_{0})+\tfrac{1}{n}B^{\circ}_{Y}+C$. Therefore, there exist
  	$a_{n}\in\Phi(x_{0})$, $u_{n}\in B^{\circ}_{Y}$ and $c'_{n}\in C$ such that
  	\begin{equation}\label{eq:image-decomp}
  		z_{n}=a_{n}+\tfrac{1}{n}u_{n}+c'_{n}.
  	\end{equation}
  	By \eqref{eq:image-split} and \eqref{eq:image-decomp}, we have
  	\begin{equation}\label{eq:image-merge}
  		y_{n}-h_{n}=a_{n}+\tfrac{1}{n}u_{n},
  		\quad\text{where}\quad
  		h_{n}:=d_{n}+c'_{n}\in C+C\subseteq C,
  	\end{equation}
  	and $\|u_{n}\|<1$ for all $n\in\N$.
  	
  	Since $\{a_{n}\}_{n\in\N}\subseteq\Phi(x_{0})$ and $\Phi(x_{0})$ is
  	$C$-sequentially compact, there exist a sequence
  	$\{e_{n}\}_{n\in\N}\subseteq C$, a point $a_{0}\in\Phi(x_{0})$ and a
  	subsequence $\{a_{n_{j}}-e_{n_{j}}\}_{j\in\N}$ such that
  	\begin{equation}\label{eq:image-conv2}
  		a_{n_{j}}-e_{n_{j}}\to a_{0}.
  	\end{equation}
  	Set $g_{j}:=h_{n_{j}}+e_{n_{j}}\in C+C\subseteq C$. It follows from
  	\eqref{eq:image-merge} and \eqref{eq:image-conv2} that
  	\[
  	y_{n_{j}}-g_{j}
  	=a_{n_{j}}-e_{n_{j}}+\tfrac{1}{n_{j}}u_{n_{j}}
  	\to a_{0}\in\Phi(x_{0})\subseteq\Phi(A),
  	\]
  	because $\|\tfrac{1}{n_{j}}u_{n_{j}}\|<\tfrac{1}{n_{j}}\to 0$. Therefore,
  	$\Phi(A)$ is $C$-sequentially compact. This completes the proof.
  \end{proof}
  
  \begin{remark}\label{rem:image-comparison}
  	Theorem \ref{thm:image} can be viewed as a set-valued counterpart of
  	\cite[Proposition 2.5]{durea2025}, where $K$-lower continuous single-valued
  	mappings were considered. Moreover, since every compact set is
  	$K$-sequentially compact for any closed convex pointed cone $K$, applying Theorem \ref{thm:image} with
  	$K=\{0\}$, in which case the monotonicity condition (iii) is automatic, we
  	recover the situation of \cite[Theorem 3.3]{han2025}, where the set $A$ was
  	assumed to be compact and no monotonicity condition was imposed on $\Phi$.
  \end{remark}
  
  The following example illustrates Theorem \ref{thm:image} and shows, in
  particular, that the image of a cone sequentially compact set need not be
  compact.
  
  \begin{example}\label{ex:image}
  	Let $X=Y=\R$ and $K=C=\R_{+}$. Consider the set
  	\[
  	A=\{0\}\cup\Big\{n+\tfrac{1}{n}:\ n\in\N\Big\}
  	\]
  	and the set-valued mapping $\Phi:\R\rightrightarrows\R$ defined by
  	$\Phi(x)=[0,x^{+}]$ for every $x\in\R$, where $x^{+}=\max\{x,0\}$. We
  	verify the assumptions of Theorem \ref{thm:image}.
  	
  	First, $A$ is $K$-sequentially compact. Indeed, let
  	$\{x_{m}\}_{m\in\N}\subseteq A$. If some element of $A$ occurs infinitely
  	many times in the sequence, then a constant subsequence converges to that
  	element of $A$ (take $c_{m}=0$). Otherwise, passing to a subsequence, we may
  	write $x_{m}=n_{m}+\tfrac{1}{n_{m}}$ with $n_{m}\to\infty$; then, with
  	$c_{m}:=n_{m}\in K$, we get
  	\[
  	x_{m}-c_{m}=\frac{1}{n_{m}}\to 0\in A.
  	\]
  	Thus $A$ is $K$-sequentially compact.
  	
  	Second, $\Phi(x)=[0,x^{+}]$ is compact for every $x\in\R$, hence
  	$C$-sequentially compact. Third, $\Phi$ is $C$-u.s.c. on $A$: indeed,
  	$d_{H}(\Phi(x),\Phi(x_{0}))=|x^{+}-x_{0}^{+}|\le|x-x_{0}|$, where $d_{H}$
  	denotes the Hausdorff distance, so that, for any open set $V\subseteq\R$
  	with $\Phi(x_{0})\subseteq V$, there is $\delta>0$ with
  	$\Phi(x_{0})+\delta B\subseteq V$ (recall that $\Phi(x_{0})$ is compact),
  	and then
  	\[
  	\Phi(x)\subseteq\Phi(x_{0})+\delta B\subseteq V\subseteq V+C
  	\]
  	for every $x\in\R$ with $|x-x_{0}|<\delta$. Finally, $\Phi$ is
  	$(K,C)$-monotone: if $x_{1}\le x_{2}$, then $x_{1}^{+}\le x_{2}^{+}$ and
  	\[
  	\Phi(x_{2})=[0,x_{2}^{+}]\subseteq[0,x_{1}^{+}]+\R_{+}=\Phi(x_{1})+C.
  	\]
  	By Theorem \ref{thm:image}, the image set
  	\[
  	\Phi(A)=\bigcup_{x\in A}\Phi(x)=[0,\infty)
  	\]
  	is $C$-sequentially compact. Note that $[0,\infty)$ is unbounded, hence not
  	compact. The conclusion can also be checked directly: any sequence
  	$\{y_{n}\}_{n\in\N}\subseteq[0,\infty)$ either is bounded, in which case it
  	admits a convergent subsequence (whose limit lies in the closed set
  	$[0,\infty)$), or admits a subsequence $\{y_{n_{k}}\}_{k\in\N}$ with
  	$y_{n_{k}}\to\infty$, and then $y_{n_{k}}-(y_{n_{k}}-1)=1\to1\in[0,\infty)$
  	with $y_{n_{k}}-1\in C$ for all $k$ large enough.
  \end{example}

  We now study the behaviour of cone sequential compactness under unions,
  products and cone convex combinations.
  
  \begin{proposition}\label{prop:union}
  	Let $A_{1},\ldots,A_{m}\subseteq Y$ be $C$-sequentially compact sets. Then
  	$\bigcup_{i=1}^{m}A_{i}$ is $C$-sequentially compact.
  \end{proposition}
  
  \begin{proof}
  	It suffices to prove the result for $m=2$; the general case follows by
  	induction. Let $\{x_{n}\}_{n\in\N}\subseteq A_{1}\cup A_{2}$. By the
  	pigeonhole principle, one of the sets $A_{1}$, $A_{2}$ contains infinitely
  	many terms of the sequence; without loss of generality, there exists a
  	subsequence $\{x_{n_{k}}\}_{k\in\N}\subseteq A_{1}$. Since $A_{1}$ is
  	$C$-sequentially compact, there exist $\{c_{k}\}_{k\in\N}\subseteq C$,
  	$a_{0}\in A_{1}$ and a subsequence $\{x_{n_{k_{j}}}-c_{k_{j}}\}_{j\in\N}$
  	such that $x_{n_{k_{j}}}-c_{k_{j}}\to a_{0}\in A_{1}\subseteq A_{1}\cup
  	A_{2}$. This completes the proof.
  \end{proof}
  
  \begin{proposition}\label{prop:product}
  	Let $Y_{1}$ and $Y_{2}$ be two normed vector spaces, and let
  	$C_{1}\subseteq Y_{1}$ and $C_{2}\subseteq Y_{2}$ be closed convex pointed
  	cones with nonempty interiors. Endow $Y_{1}\times Y_{2}$ with a product norm
  	and with the cone $C:=C_{1}\times C_{2}$. If $A_{1}\subseteq Y_{1}$ is
  	$C_{1}$-sequentially compact and $A_{2}\subseteq Y_{2}$ is
  	$C_{2}$-sequentially compact, then $A_{1}\times A_{2}$ is
  	$C$-sequentially compact in $Y_{1}\times Y_{2}$.
  \end{proposition}
  
  \begin{proof}
  	Let $\{(x_{n},y_{n})\}_{n\in\N}\subseteq A_{1}\times A_{2}$ be an arbitrary
  	sequence. Since $A_{1}$ is $C_{1}$-sequentially compact, there exist
  	$\{c_{n}^{1}\}_{n\in\N}\subseteq C_{1}$, $x_{0}\in A_{1}$ and a subsequence
  	$\{x_{n_{k}}-c_{n_{k}}^{1}\}_{k\in\N}$ such that
  	$x_{n_{k}}-c_{n_{k}}^{1}\to x_{0}$. Since $A_{2}$ is
  	$C_{2}$-sequentially compact, for the sequence
  	$\{y_{n_{k}}\}_{k\in\N}\subseteq A_{2}$ there exist
  	$\{c_{k}^{2}\}_{k\in\N}\subseteq C_{2}$, $y_{0}\in A_{2}$ and a subsequence
  	$\{y_{n_{k_{j}}}-c_{k_{j}}^{2}\}_{j\in\N}$ such that
  	$y_{n_{k_{j}}}-c_{k_{j}}^{2}\to y_{0}$. Since $\{x_{n_{k_{j}}}\}_{j\in\N}$
  	is a subsequence of $\{x_{n_{k}}\}_{k\in\N}$, we also have
  	$x_{n_{k_{j}}}-c_{n_{k_{j}}}^{1}\to x_{0}$. Therefore,
  	\[
  	(x_{n_{k_{j}}},y_{n_{k_{j}}})-(c_{n_{k_{j}}}^{1},c_{k_{j}}^{2})
  	=(x_{n_{k_{j}}}-c_{n_{k_{j}}}^{1},\ y_{n_{k_{j}}}-c_{k_{j}}^{2})
  	\to (x_{0},y_{0})\in A_{1}\times A_{2},
  	\]
  	with $(c_{n_{k_{j}}}^{1},c_{k_{j}}^{2})\in C_{1}\times C_{2}=C$. Hence
  	$A_{1}\times A_{2}$ is $C$-sequentially compact.
  \end{proof}
  
  \begin{proposition}\label{prop:convexhull}
  	Let $A_{1},\ldots,A_{m}\subseteq Y$ be $C$-sequentially compact sets. Then
  	the cone convex combination
  	\begin{equation}\label{eq:cone-convex-combination}
  		\co_{C}(A_{1},\ldots,A_{m})
  		:=\Big\{\sum_{i=1}^{m}\lambda_{i}a_{i}:\ \lambda_{i}\ge 0,\
  		\sum_{i=1}^{m}\lambda_{i}=1,\ a_{i}\in A_{i}\Big\}
  	\end{equation}
  	is $C$-sequentially compact.
  \end{proposition}
  
  \begin{proof}
  	Let $\{z_{n}\}_{n\in\N}\subseteq\co_{C}(A_{1},\ldots,A_{m})$ be an arbitrary
  	sequence. By \eqref{eq:cone-convex-combination}, for every $n\in\N$ there
  	exist $\lambda^{(n)}=(\lambda_{1}^{(n)},\ldots,\lambda_{m}^{(n)})$ with
  	$\lambda_{i}^{(n)}\ge 0$ and $\sum_{i=1}^{m}\lambda_{i}^{(n)}=1$, and
  	elements $a_{i}^{(n)}\in A_{i}$, such that
  	\begin{equation}\label{eq:comb-decomp}
  		z_{n}=\sum_{i=1}^{m}\lambda_{i}^{(n)}a_{i}^{(n)}.
  	\end{equation}
  	Since the simplex
  	$\Delta^{m-1}:=\{\lambda\in\R^{m}:\lambda_{i}\ge 0,\ \sum_{i=1}^{m}
  	\lambda_{i}=1\}$ is compact, there exist a subsequence
  	$\{n_{k}^{0}\}_{k\in\N}$ and $\lambda=(\lambda_{1},\ldots,\lambda_{m})\in
  	\Delta^{m-1}$ such that
  	\begin{equation}\label{eq:comb-lambda}
  		\lambda^{(n_{k}^{0})}\to\lambda .
  	\end{equation}
  	By the $C$-sequential compactness of $A_{1}$, there exist
  	$\{c_{k}^{(1)}\}_{k\in\N}\subseteq C$, $a_{1}^{*}\in A_{1}$ and a
  	subsequence $\{n_{k}^{1}\}_{k\in\N}\subseteq\{n_{k}^{0}\}_{k\in\N}$ such
  	that $a_{1}^{(n_{k}^{1})}-c_{k}^{(1)}\to a_{1}^{*}$. Proceeding
  	successively, for each $i=2,\ldots,m$ we use the $C$-sequential compactness
  	of $A_{i}$ to extract a further subsequence
  	$\{n_{k}^{i}\}_{k\in\N}\subseteq\{n_{k}^{i-1}\}_{k\in\N}$, a sequence
  	$\{c_{k}^{(i)}\}_{k\in\N}\subseteq C$ and a point $a_{i}^{*}\in A_{i}$ such
  	that
  	\begin{equation}\label{eq:comb-diagonal}
  		a_{i}^{(n_{k}^{i})}-c_{k}^{(i)}\to a_{i}^{*}.
  	\end{equation}
  	Set $n_{k}:=n_{k}^{m}$. Since $\{n_{k}\}_{k\in\N}$ is a subsequence of
  	$\{n_{k}^{0}\}_{k\in\N}$, \eqref{eq:comb-lambda} yields
  	$\lambda^{(n_{k})}\to\lambda$, and \eqref{eq:comb-diagonal} yields
  	\begin{equation}\label{eq:comb-allconv}
  		a_{i}^{(n_{k})}-c_{k}^{(i)}\to a_{i}^{*},\qquad i=1,\ldots,m.
  	\end{equation}
  	For every $k\in\N$, define
  	\begin{equation}\label{eq:comb-c}
  		c_{k}:=\sum_{i=1}^{m}\lambda_{i}^{(n_{k})}c_{k}^{(i)}.
  	\end{equation}
  	Since $C$ is a convex cone, we get  $c_{k}\in C$. Let
  	\begin{equation}\label{eq:comb-limit}
  		z^{*}:=\sum_{i=1}^{m}\lambda_{i}a_{i}^{*}
  		\in\co_{C}(A_{1},\ldots,A_{m}).
  	\end{equation}
  	By \eqref{eq:comb-decomp} and \eqref{eq:comb-c}, we have
  	\begin{equation}\label{eq:comb-diff}
  		z_{n_{k}}-c_{k}
  		=\sum_{i=1}^{m}\lambda_{i}^{(n_{k})}\big(a_{i}^{(n_{k})}-c_{k}^{(i)}\big).
  	\end{equation}
  	Consequently, by \eqref{eq:comb-diff}, \eqref{eq:comb-limit} and the triangle
  	inequality,
  	\begin{align}
  		\|z_{n_{k}}-c_{k}-z^{*}\|
  		&\le \Big\|\sum_{i=1}^{m}\lambda_{i}^{(n_{k})}
  		\big(a_{i}^{(n_{k})}-c_{k}^{(i)}-a_{i}^{*}\big)\Big\|
  		+ \Big\|\sum_{i=1}^{m}\big(\lambda_{i}^{(n_{k})}-\lambda_{i}\big)a_{i}^{*}
  		\Big\| \nonumber\\
  		&\le \max_{1\le i\le m}\big\|a_{i}^{(n_{k})}-c_{k}^{(i)}-a_{i}^{*}\big\|
  		+ M\sum_{i=1}^{m}\big|\lambda_{i}^{(n_{k})}-\lambda_{i}\big|,
  		\label{eq:comb-estimate}
  	\end{align}
  	where $M:=\max_{1\le i\le m}\|a_{i}^{*}\|$. By \eqref{eq:comb-allconv} and
  	$\lambda^{(n_{k})}\to\lambda$, the right-hand side of
  	\eqref{eq:comb-estimate} tends to $0$, and so
  	$z_{n_{k}}-c_{k}\to z^{*}\in\co_{C}(A_{1},\ldots,A_{m})$ with
  	$c_{k}\in C$. This proves that $\co_{C}(A_{1},\ldots,A_{m})$ is
  	$C$-sequentially compact.
  \end{proof}
  
  \begin{remark}\label{rem:convexhull}
  	Taking $m$ copies of a single set $A$ in Proposition
  	\ref{prop:convexhull}, we obtain that the set of all convex combinations of
  	exactly $m$ elements of $A$ is $C$-sequentially compact. If $Y$ is finite
  	dimensional and $d=\dim Y$, Carath\'eodory's theorem gives
  	$\co A=\co_{C}(A,\ldots,A)$ ($d+1$ copies), which recovers
  	\cite[Proposition 2.9]{durea2025}. Moreover, for convex sets $A,B$ one has
  	$\co(A\cup B)=\co_{C}(A,B)$, which recovers \cite[Proposition
  	2.8]{durea2025}. Proposition \ref{prop:convexhull} does not require
  	convexity of the sets $A_{i}$ or finite dimensionality of $Y$.
  \end{remark}

  Durea and Florea \cite{durea2024} proved that a separable $C$-sequentially
  compact set is $C$-compact, and the question of finding further sufficient
  conditions was raised in the conclusions of \cite{han2025}. The following
  theorem provides a condition of Lindel\"of type, which is well suited to
  general topological vector spaces.   The proof of Theorem \ref{thm:lindelof} is analogous to that of Theorem 2.11 in \cite{durea2024}.
  
  \begin{theorem}\label{thm:lindelof}
  	Let $Y$ be a topological vector space and let $C\subseteq Y$ be a closed
  	convex pointed cone. Let $A\subseteq Y$ be a nonempty set. If $A$ is
  	$C$-sequentially compact and $A$ is a Lindel\"of subspace of $Y$, then $A$
  	is $C$-compact.
  \end{theorem}
  
  \begin{proof}
  	Let $\{U_{\alpha}+C\}_{\alpha\in I}$ be a cover of $A$, where each $U_{\alpha}$
  	is an open subset of $Y$. Since $A$ is a Lindel\"of subspace of $Y$, this
  	cover admits a countable subcover $\{U_{n}+C\}_{n\in\N}$. We prove that the
  	latter admits a finite subcover. Suppose, on the contrary, that it does not.
  	Then, for every $n\in\N$, there exists
  	\begin{equation}\label{eq:lindelof-pick}
  		x_{n}\in A\setminus\bigcup_{i=1}^{n}(U_{i}+C).
  	\end{equation}
  	Since $A$ is $C$-sequentially compact, there exist a sequence
  	$\{c_{n}\}_{n\in\N}\subseteq C$, a point $x_{0}\in A$ and a subsequence
  	$\{x_{n_{k}}-c_{n_{k}}\}_{k\in\N}$ such that
  	\begin{equation}\label{eq:lindelof-conv}
  		x_{n_{k}}-c_{n_{k}}\to x_{0}.
  	\end{equation}
  	As $\{U_{n}+C\}_{n\in\N}$ covers $A$, there exists $m\in\N$ with
  	$x_{0}\in U_{m}+C$. The set $U_{m}+C$ is open (it is a union of translates of
  	the open set $U_{m}$), and so, by \eqref{eq:lindelof-conv}, we have
  	$x_{n_{k}}-c_{n_{k}}\in U_{m}+C$ for all $k$ large enough. Hence, for such
  	$k$,
  	\[
  	x_{n_{k}}=\bigl(x_{n_{k}}-c_{n_{k}}\bigr)+c_{n_{k}}\in U_{m}+C+C\subseteq
  	U_{m}+C,
  	\]
  	which, choosing $k$ with $n_{k}\ge m$, contradicts \eqref{eq:lindelof-pick}.
  	Therefore, $\{U_{n}+C\}_{n\in\N}$ admits a finite subcover, and $A$ is
  	$C$-compact. This completes the proof.
  \end{proof}
  
  \begin{remark}\label{rem:lindelof}
  	(i)  In a metrizable space, Lindel\"ofness is equivalent
  	to separability. Thus, in normed spaces Theorem \ref{thm:lindelof}
  	recovers \cite[Theorem 2.11]{durea2024}. The genuine advantage of
  	Theorem \ref{thm:lindelof} is that its proof does not use the metric
  	structure, so that it applies to general topological vector spaces,
  	where Lindel\"ofness and separability are no longer equivalent; for
  	instance, a separable topological vector space need not be
  	Lindel\"of.  
  	
  	(ii) Whether the Lindel\"of condition on $A$ in Theorem \ref{thm:lindelof}
  	can be relaxed further remains open. In the metrizable setting this is
  	precisely the question whether the separability assumption in
  	\cite[Theorem 2.11]{durea2024} can be dropped, a question which was already
  	raised by Durea and Florea (see \cite[Remark 2.12]{durea2024}).
  \end{remark}

  \begin{proposition}\label{prop:decreasing}
  	Let $A\subseteq Y$ be a nonempty $C$-sequentially compact set and let
  	$\{x_{n}\}_{n\in\N}\subseteq A$ be a $C$-decreasing sequence, i.e.,
  	$x_{n+1}\le_{C}x_{n}$ for every $n\in\N$. Then there exist a point
  	$x^{*}\in A$, a subsequence $\{x_{n_{k}}\}_{k\in\N}$ and a sequence
  	$\{c_{k}\}_{k\in\N}\subseteq C$ such that
  	$x_{n_{k}}-c_{k}\to x^{*}$ and
  	\begin{equation}\label{eq:decreasing-lower-bound}
  		x^{*}\le_{C}x_{n},\qquad \forall n\in\N,
  	\end{equation}
  	i.e., $x^{*}\in\bigcap_{n=1}^{\infty}(x_{n}-C)$.
  \end{proposition}
  
  \begin{proof}
  	Since $\{x_{n}\}_{n\in\N}$ is $C$-decreasing, for every $m>n$ there exists
  	$d_{n,m}\in C$ such that $x_{n}=x_{m}+d_{n,m}$, that is,
  	\begin{equation}\label{eq:decreasing-mon}
  		x_{n}-x_{m}\in C,\qquad \forall m>n.
  	\end{equation}
  	Since $A$ is $C$-sequentially compact, there exist a sequence
  	$\{c_{k}\}_{k\in\N}\subseteq C$, a point $x^{*}\in A$ and a subsequence
  	$\{x_{n_{k}}-c_{k}\}_{k\in\N}$ such that
  	\begin{equation}\label{eq:decreasing-conv}
  		x_{n_{k}}-c_{k}\to x^{*}.
  	\end{equation}
  	Fix $k\in\N$. For every $j>k$, by \eqref{eq:decreasing-mon} we have
  	$x_{n_{k}}-x_{n_{j}}\in C$, and hence
  	\[
  	x_{n_{k}}-(x_{n_{j}}-c_{j})=(x_{n_{k}}-x_{n_{j}})+c_{j}\in C+C\subseteq C.
  	\]
  	Letting $j\to\infty$ and using \eqref{eq:decreasing-conv}, the closedness of
  	$C$ gives
  	\begin{equation}\label{eq:decreasing-subseq-bound}
  		x_{n_{k}}-x^{*}\in C,\qquad \forall k\in\N,
  	\end{equation}
  	that is, $x^{*}\le_{C}x_{n_{k}}$ for every $k\in\N$. Now take an arbitrary
  	$n\in\N$ and choose $k$ with $n_{k}\ge n$. By \eqref{eq:decreasing-mon} and
  	\eqref{eq:decreasing-subseq-bound},
  	\[
  	x_{n}-x^{*}=(x_{n}-x_{n_{k}})+(x_{n_{k}}-x^{*})\in C+C\subseteq C,
  	\]
  	which proves \eqref{eq:decreasing-lower-bound}. This completes the proof.
  \end{proof}

  Next, we give a scalarization characterization of cone sequential
  compactness. Let  $e$ be a fixed element of
  $-\inv C$.
  
  \begin{theorem}\label{thm:scalarization}
  	Let $A\subseteq Y$ be a nonempty set. Then $A$ is
  	$C$-sequentially compact if and only if for any sequence
  	$\{a_{n}\}_{n\in\N}\subseteq A$, there exist $a_{0}\in A$ and a subsequence
  	$\{a_{n_{k}}\}_{k\in\N}$ such that
  	\begin{equation}\label{eq:scalarization-condition}
  		\limsup_{k\to\infty}\varphi_{e,a_{0}}(a_{n_{k}})\le 0.
  	\end{equation}
  \end{theorem}
  
  \begin{proof}
  	\textit{Necessity.} Assume that $A$ is $C$-sequentially compact and let
  	$\{a_{n}\}_{n\in\N}\subseteq A$ be arbitrary. Then there exist
  	$\{c_{n}\}_{n\in\N}\subseteq C$, $a_{0}\in A$ and a subsequence
  	$\{a_{n_{k}}-c_{n_{k}}\}_{k\in\N}$ such that
  	$a_{n_{k}}-c_{n_{k}}\to a_{0}$. Set
  	$d_{k}:=a_{n_{k}}-c_{n_{k}}-a_{0}$. Then $d_{k}\to 0$ and
  	\begin{equation}\label{eq:scal-nec}
  		a_{n_{k}}-a_{0}=d_{k}+c_{n_{k}}.
  	\end{equation}
  	Due to $e\in-\inv C$,   there exists $r>0$ such
  	that
  	\begin{equation}\label{eq:scal-r}
  		rB_{Y}\subseteq e+C .
  	\end{equation}
  	Let $\varepsilon>0$ be arbitrary. Since $d_{k}\to 0$, we have
  	$\|\tfrac{1}{\varepsilon}d_{k}\|\le r$ for all $k$ large enough, and so, by
  	\eqref{eq:scal-r}, $\tfrac{1}{\varepsilon}d_{k}\in e+C$, which means that
  	$d_{k}\in\varepsilon e+C$. Combining this with \eqref{eq:scal-nec}, we get
  	\[
  	a_{n_{k}}=a_{0}+d_{k}+c_{n_{k}}\in a_{0}+\varepsilon e+C+C
  	=a_{0}+\varepsilon e+C
  	\]
  	for all $k$ large enough. By Lemma \ref{lem:varphi-properties}(ii) applied to
  	the $C$-closed set $\{a_{0}\}$, this yields
  	$\varphi_{e,a_{0}}(a_{n_{k}})\le\varepsilon$ for all $k$ large enough.
  	Therefore, $\limsup_{k\to\infty}\varphi_{e,a_{0}}(a_{n_{k}})\le\varepsilon$
  	for every $\varepsilon>0$, and so \eqref{eq:scalarization-condition} holds.
  	
  	\textit{Sufficiency.} Let $\{a_{n}\}_{n\in\N}\subseteq A$ be arbitrary. Then there exist $a_{0}\in A$
  	and a subsequence $\{a_{n_{k}}\}_{k\in\N}$ such that
  	\eqref{eq:scalarization-condition} holds. Since
  	$\limsup_{k\to\infty}\varphi_{e,a_{0}}(a_{n_{k}})\le 0<1/j$, for every
  	$j\in\N$ there exists $K_{j}\in\N$ such that
  	\[
  	\varphi_{e,a_{0}}(a_{n_{k}})<\frac{1}{j},\qquad \forall k\ge K_{j}.
  	\]
  	We may assume that $\{K_{j}\}_{j\in\N}$ is increasing. Choose $k_{j}\ge
  	K_{j}$ with $\{k_{j}\}_{j\in\N}$ increasing. Then
  	$\varphi_{e,a_{0}}(a_{n_{k_{j}}})<1/j$, which, by Lemma
  	\ref{lem:varphi-properties}(i) applied to the set $\{a_{0}\}$, gives
  	\[
  	a_{n_{k_{j}}}\in\tfrac{1}{j}\,e+a_{0}+\inv C
  	\subseteq\tfrac{1}{j}\,e+a_{0}+C .
  	\]
  	Hence there exists $c_{j}\in C$ such that
  	$a_{n_{k_{j}}}-c_{j}=a_{0}+\tfrac{1}{j}e$, and therefore
  	\[
  	a_{n_{k_{j}}}-c_{j}\ \to\ a_{0}\in A .
  	\]
  	Thus $A$ is $C$-sequentially compact. This completes the proof.
  \end{proof}
  
  \begin{remark}\label{rem:scalarization}
  	Theorem \ref{thm:scalarization} is analogous to the sequential characterization of
  	\cite[Proposition 3.1(ii)]{han2025}, where the condition
  	$d(a_{n_{k}}-a_{0},C)\to 0$ was used.  The Gerstewitz function provides a
  	scalar quantification of the same property.
  \end{remark}

  \begin{lemma}\label{lem:lsc}
  	Let $K\subseteq X$ be a nonempty set, let $F:K\rightrightarrows Y$ be a
  	set-valued mapping with nonempty values and let $x_{0}\in K$. Assume that $F$
  	is $C$-u.s.c.\ at $x_{0}$ and that $F(x_{0})$ is $C$-sequentially compact.
  	Then, for every nonempty set $B\subseteq Y$, the function
  	\begin{equation}\label{eq:lsc-function}
  		g(x):=G_{e}(F(x),B),\qquad x\in K,
  	\end{equation}
  	is lower semicontinuous at $x_{0}$.
  \end{lemma}
  
  \begin{proof}
  	Let $\{x_{n}\}_{n\in\N}\subseteq K$ with $x_{n}\to x_{0}$, and let
  	$s:=\liminf_{n\to\infty}g(x_{n})$. We have to show that
  	$s\ge g(x_{0})$. Suppose, on the contrary, that $s<g(x_{0})$, and choose
  	$t\in\R$ with $s<t<g(x_{0})$. Since
  	$g(x_{0})=G_{e}(F(x_{0}),B)=\sup_{b\in B}\varphi_{e,F(x_{0})}(b)>t$, there
  	exists $b\in B$ such that
  	\begin{equation}\label{eq:lsc-pick}
  		\varphi_{e,F(x_{0})}(b)>t.
  	\end{equation}
  	On the other hand, since $\liminf_{n\to\infty}g(x_{n}) = s<t$,   there exists a subsequence $\left\{ {x_{n_k}} \right\}$ of $\left\{ {x_{n}} \right\}$  such that 
  	$g(x_{n_k})<t$ for all $k \in \mathbb{N}.$
  	Without loss of generality, we may assume that
  	$g(x_{n})<t$ for all $n  \in \mathbb{N}$, and hence
  	\[
  	\varphi_{e,F(x_{n})}(b)\le\sup_{b'\in B}\varphi_{e,F(x_{n})}(b')=g(x_{n})<t.
  	\]
  	By Lemma \ref{lem:varphi-properties}(i), this yields
  	$b\in te+F(x_{n})+\inv C$, i.e., there exist $y_{n}\in F(x_{n})$ and
  	$u_{n}\in\inv C$ such that
  	\begin{equation}\label{eq:lsc-decomp}
  		b=te+y_{n}+u_{n}
  	\end{equation}
  	for all $n  \in \mathbb{N}$. Since $F$ is $C$-u.s.c.\ at $x_{0}$ and $F(x_{0})$
  	is $C$-sequentially compact, by Lemma \ref{lem:seq-usc} there exist
  	$\{c_{n}\}_{n\in\N}\subseteq C$, $y_{0}\in F(x_{0})$ and a subsequence
  	$\{y_{n_{k}}-c_{n_{k}}\}_{k\in\N}$ such that
  	\begin{equation}\label{eq:lsc-conv}
  		y_{n_{k}}-c_{n_{k}}\to y_{0}.
  	\end{equation}
  	Combining \eqref{eq:lsc-decomp} and \eqref{eq:lsc-conv}, we obtain
  	\[
  	u_{n_{k}}+c_{n_{k}}=b-te-y_{n_{k}}+c_{n_{k}}
  	\to b-te-y_{0}\in C,
  	\]
  	because   $C$ is closed and
  	$u_{n_{k}}+c_{n_{k}}\in\inv C+C\subseteq C$. Hence
  	$b\in te+y_{0}+C\subseteq te+F(x_{0})+C$. Since $F(x_{0})$ is
  	$C$-sequentially compact, it is $C$-closed (see Remark
  	\ref{rem:basic-facts}(a)), and so, by Lemma
  	\ref{lem:varphi-properties}(ii),
  	\[
  	\varphi_{e,F(x_{0})}(b)\le t,
  	\]
  	which contradicts \eqref{eq:lsc-pick}. Therefore, $s\ge g(x_{0})$, which
  	shows that $g$ is lower semicontinuous at $x_{0}$. This completes the proof.
  \end{proof}
  
  \begin{remark}\label{rem:lsc}
  	Lemma \ref{lem:lsc} is the ``lower semicontinuity in the first variable''
  	part of \cite[Theorem 4.1]{han2025}; here only the $C$-upper
  	semicontinuity of $F$ is needed, while the $C$-lower semicontinuity is not
  	required.
  \end{remark}

  \begin{theorem}\label{thm:lipschitz}
  	Let $A\in\pzcY$, let $B,D\in\pzY$ be $C$-bounded sets, and let $e\in-\inv C$.
  	Assume that $\dch(B,D)<+\infty$, and let $r>0$ be such that
  	\begin{equation}\label{eq:lipschitz-r}
  		rB_{Y}\subseteq e+C .
  	\end{equation}
  	Then
  	\begin{equation}\label{eq:lipschitz-conclusion}
  		|G_{e}(A,B)-G_{e}(A,D)|\le\frac{1}{r}\,\dch(B,D).
  	\end{equation}
  \end{theorem}
  
  \begin{proof}
  	Since $e\in-\inv C$,  there exists $r>0$
  	satisfying \eqref{eq:lipschitz-r}.  It is clear that if $y_{1},y_{2}\in Y$ satisfy $y_{2}-y_{1}\in C$,
  	then
  	\begin{equation}\label{eq:lipschitz-antimono}
  		\varphi_{e,A}(y_{2})\le\varphi_{e,A}(y_{1}).
  	\end{equation}
  	Indeed, for $t\in\R$ with $y_{1}\in te+A+C$, using $C+C\subseteq C$ we get
  	\[
  	y_{2}=y_{1}+(y_{2}-y_{1})\in te+A+C+C=te+A+C,
  	\]
  	and taking infima yields \eqref{eq:lipschitz-antimono}.
  	
  	We claim  that, for all $y_{1},y_{2}\in Y$,
  	\begin{equation}\label{eq:lipschitz-pointwise}
  		|\varphi_{e,A}(y_{1})-\varphi_{e,A}(y_{2})|
  		\le\frac{1}{r}\,\|y_{1}-y_{2}\|.
  	\end{equation}
  	Set $\varepsilon:=\|y_{1}-y_{2}\|$. The case $\varepsilon=0$ is trivial, so
  	assume $\varepsilon>0$ and set $u:=\tfrac{1}{\varepsilon}(y_{1}-y_{2})$.
  	Then $\|u\|\le 1$, and so $ru\in rB_{Y}\subseteq e+C$; hence there exists
  	$c_{0}\in C$ with $ru=e+c_{0}$. Consequently,
  	\begin{equation}\label{eq:lipschitz-shift}
  		\varepsilon u=\frac{\varepsilon}{r}(ru)
  		=\frac{\varepsilon}{r}e+\frac{\varepsilon}{r}c_{0}
  		\in\frac{\varepsilon}{r}e+C .
  	\end{equation}
  	Let $t\in\R$ with $y_{2}\in te+A+C$. By \eqref{eq:lipschitz-shift} and
  	$C+C\subseteq C$,
  	\[
  	y_{1}=y_{2}+\varepsilon u\in te+A+C+\frac{\varepsilon}{r}e+C
  	=\Big(t+\frac{\varepsilon}{r}\Big)e+A+C,
  	\]
  	and so $\varphi_{e,A}(y_{1})\le t+\frac{\varepsilon}{r}$. Taking the infimum
  	over all such $t$ gives
  	\begin{equation}\label{eq:lipschitz-half1}
  		\varphi_{e,A}(y_{1})\le\varphi_{e,A}(y_{2})+\frac{1}{r}\|y_{1}-y_{2}\|.
  	\end{equation}
  	Exchanging the roles of $y_{1}$ and $y_{2}$, we obtain the symmetric
  	inequality, and \eqref{eq:lipschitz-pointwise} follows.
  	
  	Fix $b\in B$ and set
  	\[
  	R_{b}:=\inf_{\substack{d\in D\\ c\in C}}\|b-d-c\|.
  	\]
  	By \eqref{eq:cone-hausdorff}, $R_{b}\le\dch(B,D)<+\infty$. By the
  	definition of the infimum, for every $n\in\N$ there exist $d_{n}\in D$ and
  	$c_{n}\in C$ such that
  	\begin{equation}\label{eq:lipschitz-approx}
  		\|b-d_{n}-c_{n}\|\le R_{b}+\frac{1}{n}.
  	\end{equation}
  	By \eqref{eq:lipschitz-pointwise} and \eqref{eq:lipschitz-antimono}
  	(applied to $d_{n}+c_{n}$ and $d_{n}$, noting that
  	$(d_{n}+c_{n})-d_{n}=c_{n}\in C$), we get
  	\[
  	\varphi_{e,A}(b)
  	\le\varphi_{e,A}(d_{n}+c_{n})+\frac{1}{r}\|b-d_{n}-c_{n}\|
  	\le\varphi_{e,A}(d_{n})+\frac{1}{r}\|b-d_{n}-c_{n}\|.
  	\]
  	Since $d_{n}\in D$, we have
  	$\varphi_{e,A}(d_{n})\le\sup_{d\in D}\varphi_{e,A}(d)=G_{e}(A,D)$, and so,
  	by \eqref{eq:lipschitz-approx},
  	\[
  	\varphi_{e,A}(b)\le G_{e}(A,D)+\frac{1}{r}\Big(R_{b}+\frac{1}{n}\Big).
  	\]
  	Letting $n\to\infty$, we obtain
  	\begin{equation}\label{eq:lipschitz-point-estimate}
  		\varphi_{e,A}(b)\le G_{e}(A,D)+\frac{1}{r}R_{b}
  		\le G_{e}(A,D)+\frac{1}{r}\,\dch(B,D).
  	\end{equation}
  	Taking the supremum over $b\in B$ in
  	\eqref{eq:lipschitz-point-estimate} yields
  	\begin{equation}\label{eq:lipschitz-half2}
  		G_{e}(A,B)\le G_{e}(A,D)+\frac{1}{r}\,\dch(B,D).
  	\end{equation}
  	Exchanging the roles of $B$ and $D$, we also get
  	\begin{equation}\label{eq:lipschitz-half3}
  		G_{e}(A,D)\le G_{e}(A,B)+\frac{1}{r}\,\dch(B,D).
  	\end{equation}
  	Combining \eqref{eq:lipschitz-half2} and \eqref{eq:lipschitz-half3}, we
  	obtain \eqref{eq:lipschitz-conclusion}. This completes the proof.
  \end{proof}
  
  \begin{remark}\label{rem:lipschitz}
  	(i) Since $B$ and $D$ are $C$-bounded and $A$ is $C$-proper, Lemma
  	\ref{lem:Ge-basic}(iii) ensures that $G_{e}(A,B)$ and $G_{e}(A,D)$ are
  	finite, so that all the estimates in the proof of Theorem
  	\ref{thm:lipschitz} take place in $\R$.
  	(ii) The conclusion of Theorem \ref{thm:lipschitz} holds for any $r>0$
  	satisfying \eqref{eq:lipschitz-r}; one may take $L_{e}:=1/r$ as a Lipschitz
  	constant. In particular, $G_{e}(A,\cdot)$ is Lipschitz on the collection of
  	nonempty $C$-bounded sets, endowed with the cone Hausdorff distance
  	$\dch$, whenever $\dch$ is finite.
  \end{remark}

Similar to  Theorem \ref{thm:lipschitz}, we have the following theorem.
  
  \begin{theorem}\label{thm:lipschitz2}
  	Let $B,D \in\pzcY$, let $A\in\pzY$ be $C$-bounded set, and let $e\in-\inv C$.
  	Assume that $\dch(B,D)<+\infty$, and let $r>0$ be such that
  $  		rB_{Y}\subseteq e+C .$
  	Then
  $$
  		|G_{e}(B,A)-G_{e}(D,A)|\le\frac{1}{r}\,\dch(B,D).
  	$$
  \end{theorem}

  Finally, we present a parametrized version of the Weierstrass-type theorem
  of Lemma \ref{lem:weierstrass}, which yields the lower semicontinuity of the
  corresponding value function.
  
  \begin{theorem}\label{thm:param-weierstrass}
  	Let $X$ and $Y$ be two normed vector spaces and let $C\subseteq Y$ be a
  	closed convex pointed cone with $\inv C\neq\emptyset$. Let
  	$K\subseteq X$ be a nonempty compact set, let
  	$\Phi:X\rightrightarrows Y$ be a set-valued mapping, and let
  	$f:Y\to\R$ be a function. Assume that:
  	\begin{itemize}
  		\item[(i)] $\Phi(x)$ is nonempty and $C$-sequentially compact for every
  		$x\in K$;
  		\item[(ii)] $\Phi$ is $C$-u.s.c.\ on $K$;
  		\item[(iii)] $f$ is lower semicontinuous on $Y$;
  		\item[(iv)] $f$ is monotonic with respect to $C$, i.e.,
  		$y_{1}\le_{C}y_{2}\ \Longrightarrow\ f(y_{1})\le f(y_{2})$.
  	\end{itemize}
  	Define the value function
  	\begin{equation}\label{eq:value-function}
  		v(x):=\inf_{y\in\Phi(x)}f(y),\qquad x\in K.
  	\end{equation}
  	Then:
  	\begin{itemize}
  		\item[(a)] for every $x\in K$, $v(x)\in\R$ and the infimum in
  		\eqref{eq:value-function} is attained, i.e., there exists
  		$y_{x}\in\Phi(x)$ such that $v(x)=f(y_{x})$;
  		\item[(b)] $v:K\to\R$ is lower semicontinuous on $K$.
  	\end{itemize}
  \end{theorem}
  
  \begin{proof}
  	(a) Fix $x\in K$. By (i), (iii) and (iv), the set $\Phi(x)$ and the function
  	$f$ satisfy all the assumptions of Lemma \ref{lem:weierstrass}, and so there
  	exists $y_{x}\in\Phi(x)$ with $f(y_{x})=\inf_{y\in\Phi(x)}f(y)=v(x)\in\R$.
  	
  	(b) Take $x_{0}\in K$ and a sequence $\{x_{n}\}_{n\in\N}\subseteq K$ with
  	$x_{n}\to x_{0}$. It suffices to prove that
  	\begin{equation}\label{eq:value-lsc-goal}
  		v(x_{0})\le\liminf_{n\to\infty}v(x_{n}).
  	\end{equation}
  	Suppose that \eqref{eq:value-lsc-goal} is not true. Then there exists $\theta \in  \mathbb{R}$  such that
  	\begin{equation}\label{eq:value-H-goal}
  		v(x_{0})  > \theta >  \liminf_{n\to\infty}v(x_{n}).
  	\end{equation}
  	Without loss of generality,  we assume that
  	\begin{equation}\label{eq:value-G-goal}
  		v(x_{n}) < 	 \theta, \quad   \forall n \in \mathbb{N}.
  	\end{equation}
  	By (a), for every $n\in\N$ there exists $y_{n}\in\Phi(x_{n})$ such that
  	\begin{equation}\label{eq:value-attained}
  		v(x_{n})=f(y_{n}).
  	\end{equation}
  	Since $\Phi$ is $C$-u.s.c.\ at $x_{0}$ and $\Phi(x_{0})$ is
  	$C$-sequentially compact, Lemma \ref{lem:seq-usc} yields a sequence
  	$\{c_{n}\}_{n\in\N}\subseteq C$, a point $y_{0}\in\Phi(x_{0})$ and a
  	subsequence $\{y_{n_{k}}-c_{n_{k}}\}_{k\in\N}$ such that
  	\begin{equation}\label{eq:value-conv}
  		y_{n_{k}}-c_{n_{k}}\to y_{0}.
  	\end{equation}
  	Due to $c_{n_{k}}\in C$, we have $y_{n_{k}}-c_{n_{k}}\le_{C}y_{n_{k}}$, and
  	so, by (iv), \eqref{eq:value-G-goal}  and \eqref{eq:value-attained},
  	\begin{equation}\label{eq:value-mono}
  		f(y_{n_{k}}-c_{n_{k}})\le f(y_{n_{k}})=v(x_{n_{k}})   < 	 \theta.
  	\end{equation}
  	Since $f$ is lower semicontinuous on $Y$, it follows from
  	\eqref{eq:value-conv} and \eqref{eq:value-mono} that
  	\begin{equation}\label{eq:value-chain}
  		f(y_{0})\le\liminf_{k\to\infty}f(y_{n_{k}}-c_{n_{k}})
  		\le\liminf_{k\to\infty}v(x_{n_{k}})  \leq	 \theta.
  	\end{equation}
  	Moreover, we conclude from  $y_{0}\in\Phi(x_{0})$ that
  	\begin{equation}\label{eq:value-inf}
  		v(x_{0})=\inf_{y\in\Phi(x_{0})}f(y)\le f(y_{0}).
  	\end{equation}
  	Combining \eqref{eq:value-chain} and \eqref{eq:value-inf}, we obtain
  	$$
  	v(x_{0})\le\liminf_{k\to\infty}v(x_{n_{k}}) \leq	 \theta,
  	$$
  	which contradicts (\ref{eq:value-H-goal}).  This completes the proof.
  \end{proof}

 \section{Weak minimal point sets and applications to set optimization problems}\label{sec:applications}
 
 Let $A$ be a nonempty subset of $Y$ and let $a\in A$. We say that $a$ is a
 minimal point of $A$ with respect to $C$, and we write $a\in\Min(A,C)$, if
 $(A-a)\cap(-C)=\{0\}$. We say that $a$ is a weak minimal point of $A$ with
 respect to $C$ (see, e.g., \cite{luc1989,jahn2004}), and we write
 $a\in\WMin(A,C)$, if
 $$
 \WMin(A,C):=\{a\in A:(A-a)\cap(-\inv C)=\emptyset\}.
 $$
 
 Let $F:X\rightrightarrows Y$ be a set-valued mapping and let $K$ be a
 nonempty subset of $X$. We consider the following set optimization problem:
 \begin{equation}\label{eq:SOP}
 	\text{(SOP)}\qquad \min F(x)\quad\text{subject to}\quad x\in K.
 \end{equation}
 
 \begin{definition}\label{def:wl}
 	For $\varepsilon\ge 0$, an element $x_{0}\in K$ is called a weak
 	$l$-minimal $\varepsilon$-solution of (SOP) if there is no $y\in K$ such that
 	$F(y)\ll_{\varepsilon}^{l}F(x_{0})$, i.e.,
 	\[
 	W_{l}^{\varepsilon}(K):=\big\{x_{0}\in K:\ \nexists\, y\in K\ \text{with}\
 	F(y)\ll_{\varepsilon}^{l}F(x_{0})\big\}.
 	\]
 	The elements of $W_{l}(K):=W_{l}^{0}(K)$ are called weak $l$-minimal
 	solutions of (SOP).
 \end{definition}
 
 \begin{remark}\label{rem:wl-definition}
 	In \cite{han2025}, the weak $l$-minimal approximate solution set was defined
 	through an implication property; by \cite[Lemma 5.3]{han2025}, the two
 	definitions coincide whenever the values of $F$ are $C$-sequentially
 	compact, which will always be the case below.
 \end{remark}
 
 \subsection{C-sequential compactness and stability of weak minimal point sets}
 
 It follows from {\cite[Lemma 5.1]{han2025}} that every $C$-sequentially
 compact set has weak minimal points. In this subsection, we go one step
 further: we show that the weak minimal point set of a $C$-sequentially
 compact set is not only nonempty and $C$-sequentially compact, but that it
 $C$-generates the whole set, and we use this structural fact to derive
 stability properties of the weak minimal point set mapping. We first record
 a simple characterization of the points that are not weak minimal.
 
 \begin{lemma}\label{lem:wmin-char}
 	Let $A\subseteq Y$ be a nonempty set and let $a\in A$. Then
 	\begin{equation}\label{eq:wmin-characterization}
 		a\notin\WMin(A,C)\ \Longleftrightarrow\ a\in A+\inv C .
 	\end{equation}
 \end{lemma}
 
 \begin{proof}
 	If $a\in A+\inv C$, then there exist $a'\in A$ and $c\in\inv C$ with
 	$a=a'+c$, so $a'-a=-c\in-\inv C$, which gives
 	$(A-a)\cap(-\inv C)\neq\emptyset$, i.e., $a\notin\WMin(A,C)$. Conversely, if
 	$a\notin\WMin(A,C)$, then there exists $a'\in A$ with
 	$a'-a\in-\inv C$, so $a=a'+(a-a')\in A+\inv C$. This completes the proof.
 \end{proof}
 
 \begin{theorem}\label{thm:wmin}
 	Let $A\subseteq Y$ be a nonempty $C$-sequentially compact set. Then
 	$\WMin(A,C)$ is nonempty and $C$-sequentially compact.
 \end{theorem}
 
 \begin{proof}
 	The nonemptiness of $\WMin(A,C)$ follows from {\cite[Lemma 5.1]{han2025}}.
 	Let $\{w_{n}\}_{n\in\N}\subseteq\WMin(A,C)\subseteq A$ be an arbitrary
 	sequence. Since $A$ is $C$-sequentially compact, there exist a sequence
 	$\{c_{n}\}_{n\in\N}\subseteq C$, a point $w_{0}\in A$ and a subsequence
 	$\{w_{n_{k}}-c_{n_{k}}\}_{k\in\N}$ such that
 	\begin{equation}\label{eq:wmin-conv}
 		w_{n_{k}}-c_{n_{k}}\to w_{0}.
 	\end{equation}
 	We prove that $w_{0}\in\WMin(A,C)$. Suppose, on the contrary, that
 	$w_{0}\notin\WMin(A,C)$. By Lemma \ref{lem:wmin-char}, there exist
 	$a\in A$ and $c\in\inv C$ such that
 	\begin{equation}\label{eq:wmin-decomp}
 		w_{0}=a+c.
 	\end{equation}
 	By \eqref{eq:wmin-conv} and \eqref{eq:wmin-decomp}, we have
 	$(w_{n_{k}}-c_{n_{k}})-a\to c$. Since $c\in\inv C$ and $\inv C$ is open, there
 	exists $K\in\N$ such that
 	\begin{equation}\label{eq:wmin-interior}
 		d_{k}:=(w_{n_{k}}-c_{n_{k}})-a\in\inv C,\qquad \forall k\ge K.
 	\end{equation}
 	For such $k$, using the fact that $\inv C+C\subseteq\inv C$, we obtain
 	\[
 	w_{n_{k}}=a+d_{k}+c_{n_{k}}\in a+\inv C+C\subseteq a+\inv C\subseteq A+\inv C .
 	\]
 	By Lemma \ref{lem:wmin-char}, this yields
 	$w_{n_{k}}\notin\WMin(A,C)$, which contradicts
 	$\{w_{n}\}_{n\in\N}\subseteq\WMin(A,C)$. Hence $w_{0}\in\WMin(A,C)$, and so
 	$\WMin(A,C)$ is $C$-sequentially compact. This completes the proof.
 \end{proof}
 
 \begin{remark}\label{rem:wmin}
 	By Remark \ref{rem:basic-facts}(a), Theorem \ref{thm:wmin} implies in
 	particular that $\WMin(A,C)$ is $C$-closed and $C$-bounded whenever $A$ is
 	$C$-sequentially compact.
 \end{remark}
 
 Next, we show that the weak minimal points $C$-dominate the whole set. The
 following domination lemma is the key to all the subsequent stability
 results.
 
 \begin{lemma}\label{lem:wmin-domination}
 	Let $A\subseteq Y$ be a nonempty $C$-sequentially compact set. Then, for
 	every $a\in A$, there exists $w\in\WMin(A,C)$ such that
 	\begin{equation}\label{eq:wmin-domination}
 		a-w\in C,
 	\end{equation}
 	i.e., $w\leq_{C}a$.
 \end{lemma}
 
 \begin{proof}
 	Take $e\in\inv C$.  We claim that $e\notin-C$. Indeed, if
 	$e\in-C$, then  it follows from  the pointedness of $C$
 	that $e\in  C\cap(-C)=\{0\}$, and so $e=0 \in\inv C$, which contradicts $0\notin\inv C$.
 	
 	Since the singleton
 	$\{e\}$ is compact, the cone $-C$ is closed and convex, and
 	$\{e\}\cap(-C)=\emptyset$, by the strong separation theorem there exist
 	$f\in Y^{*}$ and $\alpha\in\R$ such that
 	\begin{equation}\label{eq:wmin-dom-sep}
 		f(e)>\alpha\ge\sup_{z\in-C}f(z).
 	\end{equation}
 	As $-C$ is a cone containing $0$, it follows from \eqref{eq:wmin-dom-sep}
 	that $f(z)\le0$ for every $z\in-C$ (otherwise the supremum would be
 	$+\infty$), $\sup_{z\in-C}f(z)=0$ and $\alpha\ge0$. Hence $f(e)>0$ and
 	$f(c)\ge0$ for every $c\in C$, i.e., $f\in C^{*}$. Moreover, it is easy to see that   $f(c)>0$ for
 	every $c\in\inv C$.  
 	
 	Fix $a\in A$ and set $S:=A\cap(a-C)$. Clearly $a\in S$, so
 	$S\neq\emptyset$. Moreover, $S$ is $C$-sequentially compact. Indeed, for
 	any sequence $\{s_{n}\}_{n\in\N}\subseteq S$, by the $C$-sequential
 	compactness of $A$ there exist $\{c_{n}\}_{n\in\N}\subseteq C$,
 	$s_{0}\in A$ and a subsequence $\{s_{n_{k}}-c_{n_{k}}\}_{k\in\N}$ such that
 	\begin{equation}\label{eq:wmin-dom-Sconverges}
 		s_{n_{k}}-c_{n_{k}}\to s_{0}.
 	\end{equation}
 	Since $s_{n_{k}}\in S$, we have $a-s_{n_{k}}\in C$, and hence
 	\[
 	a-\bigl(s_{n_{k}}-c_{n_{k}}\bigr)=(a-s_{n_{k}})+c_{n_{k}}\in C+C\subseteq C.
 	\]
 	Letting $k\to\infty$ in the last inclusion and using the closedness of $C$
 	together with \eqref{eq:wmin-dom-Sconverges}, we obtain $a-s_{0}\in C$,
 	that is, $s_{0}\in S$. Therefore, $S$ is $C$-sequentially compact.
 	
 	Since $f\in C^{*}$, the functional $f$ is monotone with respect to $C$, and
 	$f$ is continuous, hence lower semicontinuous on $S$. By Lemma
 	\ref{lem:weierstrass}, there exists $w\in S$ such that
 	$f(w)=\min_{x\in S}f(x)$. Then $w\in A$ and $a-w\in C$, so
 	\eqref{eq:wmin-domination} holds. It remains to prove that
 	$w\in\WMin(A,C)$. Suppose, on the contrary, that
 	$w\notin\WMin(A,C)$. Then there exists $y\in A$ such that
 	$y-w\in-\inv C$. Since $f(c)>0$ for every $c\in\inv C$, we get
 	$f(y-w)<0$, i.e., $f(y)<f(w)$. On the other hand, using $a-w\in C$ and
 	$w-y\in\inv C\subseteq C$, we have
 	\[
 	a-y=(a-w)+(w-y)\in C+C\subseteq C,
 	\]
 	so $y\in A\cap(a-C)=S$. This contradicts the minimality of $f(w)$ on $S$.
 	Hence $w\in\WMin(A,C)$. This completes the proof.
 \end{proof}
 
 \begin{theorem}\label{thm:wmin-saturation}
 	Let $A\subseteq Y$ be a nonempty $C$-sequentially compact set. Then
 	\begin{equation}\label{eq:wmin-saturation}
 		\WMin(A,C)+C=A+C.
 	\end{equation}
 	Equivalently, every point of $A$ is $C$-dominated by a weak minimal point:
 	for every $a\in A$ there exists $w\in\WMin(A,C)$ with $a-w\in C$.
 \end{theorem}
 
 \begin{proof}
 	By Lemma \ref{lem:wmin-domination}, $A\subseteq\WMin(A,C)+C$. Adding $C$
 	and using $C+C\subseteq C$, we obtain
 	$A+C\subseteq\WMin(A,C)+C$. The converse inclusion follows from
 	$\WMin(A,C)\subseteq A$. Hence \eqref{eq:wmin-saturation} holds. This
 	completes the proof.
 \end{proof}
 
 \begin{remark}\label{rem:wmin-saturation}
 	Theorem \ref{thm:wmin-saturation} strengthens Theorem \ref{thm:wmin} and
 	\cite[Lemma 5.1]{han2025}: not only is $\WMin(A,C)$ nonempty, but the
 	$C$-saturation of any $C$-sequentially compact set is entirely generated by
 	its weak minimal points. In the terminology of vector optimization, Theorem
 	\ref{thm:wmin-saturation} says that every $C$-sequentially compact set has
 	the (weak) domination property; compare with the classical domination
 	property studied in \cite{luc1989}. This domination property is specific to
 	$C$-sequentially compact sets: the bounded set
 	$A=\{(1/n,1+1/n): n\in\N\}\subseteq\R^{2}$ with $C=\R^{2}_{+}$ satisfies
 	$\WMin(A,C)=\emptyset$, so its points are not $C$-dominated by weak minimal
 	points at all.
 \end{remark}
 
 \begin{theorem}\label{thm:wmin-stability}
 	Let $A,B\subseteq Y$ be nonempty $C$-sequentially compact sets. Then
 	$\WMin(A,C)$ and $\WMin(B,C)$ are nonempty and $C$-sequentially compact,
 	and
 	\begin{equation}\label{eq:wmin-stability}
 		\dch\bigl(\WMin(A,C),\WMin(B,C)\bigr)\le\dch(A,B).
 	\end{equation}
 	In particular, if $\dch(A,B)=0$, then
 	\[
 	\WMin(A,C)\subseteq\cl\bigl(\WMin(B,C)+C\bigr),
 	\qquad
 	\WMin(B,C)\subseteq\cl\bigl(\WMin(A,C)+C\bigr).
 	\]
 \end{theorem}
 
 \begin{proof}
 	The first assertion follows from Theorem \ref{thm:wmin}. Set
 	$d:=\dch(A,B)$. If $d=+\infty$, there is nothing to prove, so assume that
 	$d<+\infty$. Fix $w\in\WMin(A,C)\subseteq A$. By
 	\eqref{eq:cone-hausdorff},
 	\[
 	\inf_{\substack{b\in B\\ c\in C}}\|w-b-c\|\le d.
 	\]
 	Hence, for every $\eta>0$, there exist $b\in B$ and $c_{1}\in C$ such that
 	\begin{equation}\label{eq:wmin-stab-approx}
 		\|w-b-c_{1}\|\le d+\eta.
 	\end{equation}
 	By Lemma \ref{lem:wmin-domination} applied to $B$, there exists
 	$v\in\WMin(B,C)$ such that $b-v\in C$. Set
 	$c_{2}:=(b-v)+c_{1}\in C+C\subseteq C$. By \eqref{eq:wmin-stab-approx},
 	\[
 	w-v=(w-b-c_{1})+c_{2},
 	\]
 	and hence
 	\[
 	\inf_{\substack{v'\in\WMin(B,C)\\ c\in C}}\|w-v'-c\|
 	\le\|w-v-c_{2}\|
 	=\|w-b-c_{1}\|\le d+\eta.
 	\]
 	Letting $\eta\to0$, we obtain
 	\[
 	\inf_{\substack{v'\in\WMin(B,C)\\ c\in C}}\|w-v'-c\|\le d.
 	\]
 	Since $w\in\WMin(A,C)$ is arbitrary,
 	\begin{equation}\label{eq:wmin-stab-half1}
 		\sup_{w\in\WMin(A,C)}\inf_{\substack{v'\in\WMin(B,C)\\ c\in C}}\|w-v'-c\|
 		\le d.
 	\end{equation}
 	Exchanging the roles of $A$ and $B$, we obtain the symmetric estimate, and
 	\eqref{eq:wmin-stability} follows from \eqref{eq:cone-hausdorff}. The last
 	assertion follows from \eqref{eq:wmin-stability} and the observation made
 	after Definition \ref{def:cone-hausdorff}. This completes the proof.
 \end{proof}
 
 \begin{remark}\label{rem:wmin-stability}
 	Theorem \ref{thm:wmin-stability} shows that the mapping
 	$A\mapsto\WMin(A,C)$ is $1$-Lipschitz with respect to the cone Hausdorff
 	distance on the class of $C$-sequentially compact sets. Example
 	\ref{ex:wmin-stability} below shows that the Lipschitz constant $1$ in
 	\eqref{eq:wmin-stability} is optimal.
 \end{remark}
 
 The next result is a parametric version of the above stability property: the
 weak minimal point set mapping inherits the cone upper semicontinuity from
 the data.
 
 \begin{theorem}\label{thm:wmin-parametric}
 	Let $(\Lambda,d_{\Lambda})$ be a metric space and let
 	$A:\Lambda\rightrightarrows Y$ be a set-valued mapping with nonempty
 	$C$-sequentially compact values. If $A$ is  $C$-continuous  at
 	$\lambda_{0}\in\Lambda$, then the weak minimal point set mapping
 	$\lambda\mapsto\WMin(A(\lambda),C)$ is $C$-u.s.c.\ at $\lambda_{0}$, i.e.,
 	for every open set $V\subseteq Y$ with
 	$\WMin(A(\lambda_{0}),C)\subseteq V$, there exists a neighborhood $U$ of
 	$\lambda_{0}$ such that
 	\[
 	\WMin(A(\lambda),C)\subseteq V+C,\qquad \forall\lambda\in U.
 	\]
 \end{theorem}
 
 \begin{proof}
 	Suppose, on the contrary, that the mapping
 	$\lambda\mapsto\WMin(A(\lambda),C)$ is not $C$-u.s.c.\ at $\lambda_{0}$.
 	Then there exist an open set $V\subseteq Y$ with
 	$\WMin(A(\lambda_{0}),C)\subseteq V$, a sequence
 	$\{\lambda_{n}\}_{n\in\N}\subseteq\Lambda$ with
 	$\lambda_{n}\to\lambda_{0}$ and points
 	$w_{n}\in\WMin(A(\lambda_{n}),C)$ such that
 	\begin{equation}\label{eq:wmin-param-outside}
 		w_{n}\notin V+C,\qquad \forall n\in\N.
 	\end{equation}
 	Since $A$ is $C$-u.s.c.\ at $\lambda_{0}$, $A(\lambda_{0})$ is
 	$C$-sequentially compact and $w_{n}\in A(\lambda_{n})$, by Lemma
 	\ref{lem:seq-usc} there exist $\{c_{n}\}_{n\in\N}\subseteq C$,
 	$w_{0}\in A(\lambda_{0})$ and a subsequence (which, after relabeling, we
 	denote by the same symbols) such that
 	\begin{equation}\label{eq:wmin-param-conv}
 		w_{n}-c_{n}\to w_{0}.
 	\end{equation}
 	We claim that $w_{0}\notin V$. Indeed, if $w_{0}\in V$, then, since $V$ is
 	open, there exists $r>0$ such that $w_{0}+rB_{Y}\subseteq V$. By
 	\eqref{eq:wmin-param-conv}, $w_{n}-c_{n}\in w_{0}+rB_{Y}\subseteq V$ for
 	all $n$ large enough, and then $w_{n}=(w_{n}-c_{n})+c_{n}\in V+C$, which
 	contradicts \eqref{eq:wmin-param-outside}. Hence $w_{0}\notin V$, and since
 	$\WMin(A(\lambda_{0}),C)\subseteq V$, we get
 	$w_{0}\notin\WMin(A(\lambda_{0}),C)$. By Lemma \ref{lem:wmin-char}, there
 	exist $a\in A(\lambda_{0})$ and $c_{0}\in\inv C$ such that
 	$w_{0}=a+c_{0}$. Since $\inv C$ is open, there exists $\varepsilon>0$ such
 	that
 	\begin{equation}\label{eq:wmin-param-ball}
 		c_{0}+2\varepsilon B_{Y}\subseteq\inv C.
 	\end{equation}
 	Since $A(\lambda_{0})\cap(a+\varepsilon B_{Y}^{\circ})\neq\emptyset$ and
 	$A$ is $C$-l.s.c.\ at $\lambda_{0}$, there exists a neighborhood $U_{0}$ of
 	$\lambda_{0}$ such that
 	\begin{equation}\label{eq:wmin-param-lsc}
 		A(\lambda)\cap\bigl(a+\varepsilon B_{Y}^{\circ}-C\bigr)\neq\emptyset,
 		\qquad\forall\lambda\in U_{0}.
 	\end{equation}
 	For every $n$ large enough we have $\lambda_{n}\in U_{0}$ and, by
 	\eqref{eq:wmin-param-conv},
 	\begin{equation}\label{eq:wmin-param-close}
 		\bigl\|(w_{n}-c_{n})-w_{0}\bigr\|<\varepsilon.
 	\end{equation}
 	For such $n$, by \eqref{eq:wmin-param-lsc} there exist
 	$a_{n}\in A(\lambda_{n})$, $v_{n}\in a+\varepsilon B_{Y}^{\circ}$ and
 	$c_{n}'\in C$ such that $a_{n}=v_{n}-c_{n}'$. Combining this with
 	$w_{0}=a+c_{0}$, we obtain
 	\[
 	\begin{aligned}
 		w_{n}-a_{n}&=(w_{n}-c_{n})-a_{n}+c_{n}\\
 		&=(w_{n}-c_{n})-v_{n}+c_{n}'+c_{n}\\
 		&=c_{0}+(a-v_{n})+\bigl((w_{n}-c_{n})-w_{0}\bigr)+c_{n}'+c_{n}.
 	\end{aligned}
 	\]
 	Set
 	$\theta_{n}:=(a-v_{n})+\bigl((w_{n}-c_{n})-w_{0}\bigr)$. Since
 	$v_{n}\in a+\varepsilon B_{Y}^{\circ}$, we have
 	$\|a-v_{n}\|<\varepsilon$, and by \eqref{eq:wmin-param-close} we get
 	$\|\theta_{n}\|<2\varepsilon$. It follows from \eqref{eq:wmin-param-ball}
 	that $c_{0}+\theta_{n}\in\inv C$. Moreover, $c_{n}'+c_{n}\in C+C\subseteq
 	C$, and using $\inv C+C\subseteq\inv C$, we get
 	\[
 	w_{n}-a_{n}=c_{0}+\theta_{n}+c_{n}'+c_{n}\in\inv C,
 	\]
 	that is, $w_{n}\in A(\lambda_{n})+\inv C$. By Lemma \ref{lem:wmin-char},
 	this yields $w_{n}\notin\WMin(A(\lambda_{n}),C)$, which contradicts the
 	choice of $w_{n}$. Hence the mapping
 	$\lambda\mapsto\WMin(A(\lambda),C)$ is $C$-u.s.c.\ at $\lambda_{0}$. This
 	completes the proof.
 \end{proof}

 The following two examples illustrate Theorems
 \ref{thm:wmin-saturation} and \ref{thm:wmin-stability}.
 
 \begin{example}\label{ex:wmin-saturation}
 	Let $Y=\R^{2}$ and $C=\R^{2}_{+}$. Consider the closed quarter disk
 	\[
 	A=\bigl\{(x,y)\in\R^{2}:\ x^{2}+y^{2}\le1,\ x\ge0,\ y\ge0\bigr\}.
 	\]
 	Since $A$ is compact, it is $C$-sequentially compact. It is easy to see that
 	$$
 	\WMin(A,C)=\bigl([0,1]\times\{0\}\bigr)\cup\bigl(\{0\}\times[0,1]\bigr).
 	$$
 	For every
 	$(x,y)\in A$ we have
 	\[
 	(x,y)-(x,0)=(0,y)\in C\qquad\text{and}\qquad (x,0)\in\WMin(A,C),
 	\]
 	which illustrates the domination property of Lemma
 	\ref{lem:wmin-domination}. Moreover, since $(0,0)\in A\subseteq C$, we get
 	\[
 	A+C=\R^{2}_{+}=\WMin(A,C)+C,
 	\]
 	so the saturation identity of Theorem \ref{thm:wmin-saturation} holds.
 \end{example}
 
 \begin{example}\label{ex:wmin-stability}
 	Let $Y=\R^{2}$, $C=\R^{2}_{+}$ and fix $\varepsilon\in(0,1)$. Consider the
 	two compact sets
 	\[
 	A=[0,1]\times[0,1],
 	\qquad
 	B=\bigl\{(x,y)\in\R^{2}:\ x=\varepsilon,\ 0\le y\le1\bigr\}.
 	\]
 	Both sets are compact, hence $C$-sequentially compact. It is clear that
 	\[
 	\WMin(A,C)=\bigl([0,1]\times\{0\}\bigr)\cup\bigl(\{0\}\times[0,1]\bigr),
 	\qquad
 	\WMin(B,C)=\{(\varepsilon,0)\}.
 	\]
 	We claim that
 	\begin{equation}\label{eq:ex-wmin-stability-eq}
 		\dch(A,B)=\dch\bigl(\WMin(A,C),\WMin(B,C)\bigr)=\varepsilon.
 	\end{equation}
 	Indeed, for $a=(x,y)\in A$, every point of $B$ has first coordinate
 	$\varepsilon$, so, writing $b=(\varepsilon,y')\in B$ and
 	$c=(c_{1},c_{2})\in C$,
 	\[
 	\inf_{\substack{b\in B\\ c\in C}}\|a-b-c\|
 	=\bigl\|(\min\{x-\varepsilon,0\},0)\bigr\|
 	=\begin{cases}0,& x\ge\varepsilon,\\ \varepsilon-x,& x<\varepsilon,\end{cases}
 	\]
 	hence
 	\[
 	\sup_{a\in A}\inf_{\substack{b\in B\\ c\in C}}\|a-b-c\|=\varepsilon.
 	\]
 	On the other hand, for every $b=(\varepsilon,y)\in B$, choosing
 	$a=(\varepsilon,y)\in A$ and $c=0$ gives $\|b-a-c\|=0$, and so
 	\[
 	\sup_{b\in B}\inf_{\substack{a\in A\\ c\in C}}\|b-a-c\|=0.
 	\]
 	Thus $\dch(A,B)=\varepsilon$. Similarly, for $w\in\WMin(A,C)$ one computes
 	\[
 	\inf_{\substack{v\in\WMin(B,C)\\ c\in C}}\|w-v-c\|
 	=\begin{cases}\varepsilon-x,& w=(x,0),\ x<\varepsilon,\\
 		0,& w=(x,0),\ x\ge\varepsilon,\\
 		\varepsilon,& w=(0,y),\end{cases}
 	\]
 	Moreover, the equality $(\varepsilon,0)-(0,0)-(\varepsilon,0)=0$ shows that
 	the reverse excess vanishes, and hence
 	$\dch(\WMin(A,C),\WMin(B,C))=\varepsilon$. Thus
 	\eqref{eq:ex-wmin-stability-eq} holds. This shows that the estimate
 	\eqref{eq:wmin-stability} of Theorem \ref{thm:wmin-stability} holds with
 	equality, and hence the Lipschitz constant $1$ cannot be improved.
 \end{example}
 
 \subsection{A gap function and an asymptotic error bound}
 
 In this subsection, we assume that $K\subseteq X$ is a nonempty compact set
 and that $F:K\rightrightarrows Y$ is $C$-continuous with nonempty
 $C$-sequentially compact values. Fix $e\in-\inv C$.
 
 \begin{definition}\label{def:gap}
 	The function $\Theta:K\to\R$ defined by
 	\begin{equation}\label{eq:gap-def}
 		\Theta(x):=\min_{y\in K}\xi(y,x)
 		=\min_{y\in K}G_{e}(F(y),F(x)),\qquad x\in K,
 	\end{equation}
 	is called the gap function of the problem (SOP), where $\xi (y,x) = G_{e}(F(y),F(x))$.  
 \end{definition}
 
 Since $K$ is compact and, by Lemma \ref{lem:xi-continuous}, the function
 $\xi(\cdot,\cdot)$ is continuous on $K\times K$, the minimum in
 \eqref{eq:gap-def} is attained, so that $\Theta$ is well defined.
 
 \begin{theorem}\label{thm:gap}
 	The gap function $\Theta$ defined in \eqref{eq:gap-def} has the following
 	properties:
 	\begin{itemize}
 		\item[(a)] $\Theta(x)\le 0$ for every $x\in K$;
 		\item[(b)] $\Theta(x)=0$ if and only if $x\in W_{l}(K)$;
 		\item[(c)] $\Theta$ is continuous on $K$.
 	\end{itemize}
 \end{theorem}
 
 \begin{proof}
 	(a) Taking $y=x$ in \eqref{eq:gap-def} and using Lemma
 	\ref{lem:Ge-basic}(ii), we get $\Theta(x)\le\xi(x,x)$. Since
 	$\xi(x,x)=G_{e}(F(x),F(x))=0$ by the same lemma, it follows that
 	$\Theta(x)\le0$.
 	
 	(b) Let $\bar{x}\in K$ with $\Theta(\bar{x})=0$. Then
 	$\xi(y,\bar{x})\ge 0$ for every $y\in K$. If
 	$\bar{x}\notin W_{l}(K)$, then there exists $y_{0}\in K$ such that
 	$F(\bar{x})\subseteq F(y_{0})+\inv C$, and Lemma \ref{lem:strict}(ii) (with
 	$r=0$) gives $\xi(y_{0},\bar{x})=G_{e}(F(y_{0}),F(\bar{x}))<0$, a
 	contradiction. Hence $\bar{x}\in W_{l}(K)$.
 	
 	Conversely, let $\bar{x}\in W_{l}(K)$. Then for every $y\in K$ we have
 	$F(\bar{x})\nsubseteq F(y)+\inv C$. If
 	$\xi(y',\bar{x})=G_{e}(F(y'),F(\bar{x}))<0$ for some $y'\in K$, then Lemma
 	\ref{lem:strict}(i) (with $r=0$) gives
 	$F(\bar{x})\subseteq F(y')+\inv C$, a contradiction. Hence
 	$\xi(y,\bar{x})\ge 0$ for every $y\in K$, and so $\Theta(\bar{x})\ge 0$.
 	Together with (a), this yields $\Theta(\bar{x})=0$.
 	
 	(c) Let $\{x_{n}\}_{n\in\N}\subseteq K$ with $x_{n}\to x \in K$. By
 	\eqref{eq:gap-def}, for every $n\in\N$ there exists $y_{n}\in K$ such that
 	$\Theta(x_{n})=\xi(y_{n},x_{n})$. Since $K$ is compact, passing to a
 	subsequence, we may assume that $y_{n}\to y^{*}$ for some $y^{*}\in K$. We
 	first prove that
 	\begin{equation}\label{eq:gap-lsc}
 		\liminf_{n \to \infty} \Theta(x_n) \geq \Theta(x).
 	\end{equation}
 	Suppose that \eqref{eq:gap-lsc} is not true. Then there exists
 	$\lambda\in\R$ such that
 	\begin{equation}\label{eq:gapG-lsc}
 		\liminf_{n\to\infty}\Theta(x_{n})<\lambda<\Theta(x).
 	\end{equation}
 	Passing to a further subsequence (again denoted by the same symbols), we may
 	assume that $\Theta(x_{n})<\lambda$ for all $n\in\N$. By the continuity of
 	$\xi$ (Lemma \ref{lem:xi-continuous}) and the equality
 	$\Theta(x_{n})=\xi(y_{n},x_{n})$, we have
 	\[
 	\lambda\ge\lim_{n\to\infty}\Theta(x_{n})
 	=\lim_{n\to\infty}\xi(y_{n},x_{n})
 	=\xi(y^{*},x)\ge\min_{y\in K}\xi(y,x)=\Theta(x),
 	\]
 	which contradicts \eqref{eq:gapG-lsc}. Therefore, \eqref{eq:gap-lsc} holds.
 	
 	On the other hand, take $\bar{y}\in K$ with
 	$\Theta(x)=\xi(\bar{y},x)$. Again by the continuity of $\xi$,
 	\[
 	\limsup_{n\to\infty}\Theta(x_{n})
 	\le\limsup_{n\to\infty}\xi(\bar{y},x_{n})
 	=\xi(\bar{y},x)=\Theta(x).
 	\]
 	This together with \eqref{eq:gap-lsc} implies that
 	\[
 	\Theta(x)\le\liminf_{n\to\infty}\Theta(x_{n})
 	\le\limsup_{n\to\infty}\Theta(x_{n})\le\Theta(x),
 	\]
 	and so $\Theta(x_{n})\to\Theta(x)$. This completes the proof.
 \end{proof}
 
 \begin{theorem} \label{thm:errorbound}
 	Under the assumptions of Theorem \ref{thm:gap}, for any sequence
 	$\{x_{n}\}_{n\in\N}\subseteq K$, one has
 	\begin{equation}\label{eq:error-bound}
 		\lim_{n\to\infty}\Theta(x_{n})=0
 		\ \Longleftrightarrow\
 		\lim_{n\to\infty}d(x_{n},W_{l}(K))=0.
 	\end{equation}
 	Moreover, for every $\delta>0$ there exists $\varepsilon_{0}>0$ such
 	that, for every $x\in K$,
 	\begin{equation}\label{eq:error-bound-eps}
 		\Theta(x)>-\varepsilon_{0}\ \Longrightarrow\ d(x,W_{l}(K))<\delta.
 	\end{equation}
 \end{theorem}
 
 \begin{proof}
 	($\Leftarrow$) Assume that $d(x_{n},W_{l}(K))\to 0$. For every $n\in\N$
 	choose $w_{n}\in W_{l}(K)$ such that
 	$d(x_{n},w_{n})\le d(x_{n},W_{l}(K))+\tfrac{1}{n}$; then
 	$d(x_{n},w_{n})\to 0$. Since $\Theta$ is continuous on the compact set $K$
 	(Theorem \ref{thm:gap}(c)), it is uniformly continuous. Therefore,
 	\[
 	|\Theta(x_{n})-\Theta(w_{n})|\to 0.
 	\]
 	By Theorem \ref{thm:gap}(b), $\Theta(w_{n})=0$, and hence
 	$\Theta(x_{n})\to 0$.
 	
 	($\Rightarrow$) Suppose, on the contrary, that there exist
 	$\delta_{0}>0$ and a subsequence $\{x_{n_{k}}\}_{k\in\N}$ such that
 	$\Theta(x_{n_{k}})\to 0$ and
 	\begin{equation}\label{eq:error-bound-contra}
 		d(x_{n_{k}},W_{l}(K))\ge\delta_{0},\qquad \forall k\in\N.
 	\end{equation}
 	Since $K$ is compact, there exist a further subsequence (again denoted by
 	$\{x_{n_{k}}\}$) and $x^{*}\in K$ with $x_{n_{k}}\to x^{*}$. By the
 	continuity of $\Theta$,
 	$\Theta(x^{*})=\lim_{k\to\infty}\Theta(x_{n_{k}})=0$, and so, by Theorem
 	\ref{thm:gap}(b), $x^{*}\in W_{l}(K)$. Consequently,
 	\[
 	d(x_{n_{k}},W_{l}(K))\le d(x_{n_{k}},x^{*})\to 0,
 	\]
 	which contradicts \eqref{eq:error-bound-contra}. Hence
 	\eqref{eq:error-bound} holds.

 	It is clear that
 	\eqref{eq:error-bound-eps} is equivalent to
 	\begin{equation}\label{eq:error-bound-fan}
 		\forall \delta>0,\ \exists \varepsilon_0>0,\ \forall x\in K,\quad
 		d(x,W_l(K))\ge \delta\ \Longrightarrow\ \Theta(x)\le -\varepsilon_0 .
 	\end{equation}
 	Fix an arbitrary \(\delta>0\). Define
 	\[
 	K_\delta:=\{x\in K:\ d(x,W_l(K))\ge \delta\}.
 	\]
 	If \(K_\delta=\varnothing\), then   $d(x,W_l(K))<\delta$    for every \(x\in K\).
 	Hence \eqref{eq:error-bound-eps} holds automatically. Therefore, in what follows we assume $ K_\delta\neq\varnothing.$
 	Let
 	\[
 	m_\delta:=\sup_{x\in K_\delta}\Theta(x).
 	\]
 	By Theorem  \ref{thm:gap}(a), for all \(x\in K_\delta\subseteq K\), we have \(\Theta(x)\le 0\), and hence $m_\delta\le 0.$
 	
 	We now show that $m_\delta<0.$
 	Suppose to the contrary that $m_\delta=0.$
 	By the definition of the supremum, there exists a sequence \(\{x_n\}_{n\in\mathbb N}\subseteq K_\delta\) such that
 	\[
 	\Theta(x_n)>-\frac1n,\qquad n=1,2,\dots
 	\]
 	Since \(K_\delta\) is compact, there exists a subsequence \(\{x_{n_k}\}_{k\in\mathbb N}\) converging to some point \(x_0\in K_\delta\). Moreover, since \(\Theta\) is upper semicontinuous,
 	\[
 	\Theta(x_0)\ge \limsup_{k\to\infty}\Theta(x_{n_k}) \ge  \limsup_{k\to\infty} (-\frac1{n_k}) =0.
 	\]
 	It follows from  Theorem  \ref{thm:gap}(a)  that \(\Theta(x_0)\le 0\), and so  $ \Theta(x_0)=0.$
 	By Theorem  \ref{thm:gap}(b), \(\Theta(x_0)=0\) is equivalent to
 	$ x_0\in W_l(K).$
 	However, \(x_0\in K_\delta\), and by the definition of \(K_\delta\),
 	\[
 	d(x_0,W_l(K))\ge \delta>0,
 	\]
 	which contradicts \(x_0\in W_l(K)\). Therefore, we get $m_\delta<0.$
 	
 	Set $\varepsilon_0:=-m_\delta>0.$
 	Since \(m_\delta\) is the supremum of \(\Theta\) over \(K_\delta\), for every \(x\in K_\delta\),
 	\[
 	\Theta(x)\le m_\delta=-\varepsilon_0.
 	\]
 	That is,
 	\[
 	d(x,W_l(K))\ge \delta
 	\quad\Longrightarrow\quad
 	\Theta(x)\le -\varepsilon_0.
 	\]
 	This means that \eqref{eq:error-bound-fan} holds.
 	This completes the proof.
 \end{proof}
 
 \begin{remark}\label{rem:error-bound}
 	Theorem \ref{thm:errorbound} shows that the gap function $\Theta$ provides
 	an exact asymptotic error bound for the problem (SOP): whenever
 	$\Theta(x)$ is close to $0$, the point $x$ is necessarily close to the weak
 	$l$-minimal solution set. This property is useful for designing numerical
 	termination criteria for set optimization algorithms.  
 \end{remark}
 
 \subsection{Stability of the approximate weak l-minimal solution sets}
 
 Throughout this subsection, we keep the assumptions of Subsection~4.2:
 $K\subseteq X$ is a nonempty compact set, $F:K\rightrightarrows Y$ is
 $C$-continuous with nonempty $C$-sequentially compact values, and
 $e\in-\inv C$ is fixed.
 
 \begin{theorem}\label{thm:wl-existence}
 	Under the standing assumptions of this subsection, for every
 	$\varepsilon\ge0$, the approximate weak $l$-minimal solution set
 	$W_{l}^{\varepsilon}(K)$ is nonempty and compact.
 \end{theorem}
 
 \begin{proof}
 	Since $F$ is $C$-continuous with nonempty $C$-sequentially compact values,
 	it follows from {\cite[Lemmas 5.6 and 5.7]{han2025}} that
 	$W_{l}^{\varepsilon}(K)$ is nonempty.
 	It remains to show that $W_{l}^{\varepsilon}(K)$ is compact. Since $W_{l}^{\varepsilon}(K) \subseteq K$
 	and $K$ is compact, it suffices to prove that $W_{l}^{\varepsilon}(K)$ is closed. Let
 	$\{x_{n}\}_{n\in\N}\subseteq W_{l}^{\varepsilon}(K)$ with $x_{n}\to x_{0}$. Since $K$ is
 	compact, we get  $x_{0}\in K$. Suppose, on the contrary, that
 	$x_{0}\notin W_{l}^{\varepsilon}(K)$. Then there exists $y_{0}\in K$ such that
 	\begin{equation}\label{eq:wl-closed-inclusion}
 		F(x_{0})\subseteq F(y_{0})+\inv C - \varepsilon e.
 	\end{equation}
 	The set $V:=F(y_{0})+\inv C - \varepsilon e$ is open  and contains $F(x_{0})$ by \eqref{eq:wl-closed-inclusion}.
 	Since $F$ is $C$-u.s.c.\ at $x_{0}$, there exists a neighborhood $U$ of
 	$x_{0}$ such that
 	\begin{equation}\label{eq:wl-closed-usc}
 		F(x)\subseteq V+C=F(y_{0})+\inv C - \varepsilon e +C
 		\subseteq F(y_{0})+\inv C - \varepsilon e,\qquad \forall x\in U.
 	\end{equation}
 	Since $x_{n}\to x_{0}$, we have
 	$x_{n}\in U$ for all $n$ large enough, and then
 	\eqref{eq:wl-closed-usc} yields $F(x_{n})\subseteq F(y_{0})+\inv C - \varepsilon e$, i.e.,
 	$F(y_{0}) \ll_{\varepsilon}^{l}  F(x_{n})$, which contradicts $x_{n}\in W_{l}^{\varepsilon}(K)$. Hence
 	$x_{0}\in W_{l}^{\varepsilon}(K)$, and $W_{l}^{\varepsilon}(K)$ is closed. This completes the proof.
 \end{proof}
 
 \begin{remark}
 	The closedness of $W_{l}^{\varepsilon}(K)$ in Theorem
 	\ref{thm:wl-existence} uses only the $C$-upper semicontinuity of $F$,
 	whereas the nonemptiness is obtained through the scalarization sets
 	$H(\varepsilon,x)$ of \cite{han2025}, for which the $C$-lower
 	semicontinuity of $F$ is also needed (see \cite[Lemmas 5.6 and
 	5.7]{han2025}).
 \end{remark}

 \begin{theorem}\label{thm:perturbation}
 	Under the standing assumptions of this subsection, consider the set-valued mapping
 	$\mathcal{W}:[0,\infty)\rightrightarrows K$ defined by
 	$\mathcal{W}(\varepsilon):=W_{l}^{\varepsilon}(K)$. Then:
 	\begin{itemize}
 		\item[(i)] \begin{equation}\label{eq:perturbation-scalarization}
 			x_{0}\in W_{l}^{\varepsilon}(K)
 			\ \Longleftrightarrow\ \Theta(x_{0})\ge-\varepsilon,
 			\qquad x_{0}\in K,\ \varepsilon\ge 0, 
 		\end{equation} where $\Theta$ is the gap function defined in
 		\eqref{eq:gap-def};
 		\item[(ii)]   \begin{equation}\label{eq:perturbation-iii}
 			W_{l}(K)=\bigcap_{\varepsilon>0}W_{l}^{\varepsilon}(K)
 			=\{x\in K:\Theta(x) =  0\};
 		\end{equation}
 		\item[(iii)] for every $\delta>0$ there exists $\varepsilon_{0}>0$ such that,
 		for every $\varepsilon\in(0,\varepsilon_{0})$ and every
 		$x_{\varepsilon}\in W_{l}^{\varepsilon}(K)$, one has
 		$d(x_{\varepsilon},W_{l}(K))<\delta$;
 		\item[(iv)] $\mathcal{W}$ is upper semicontinuous at $\varepsilon=0$.
 	\end{itemize}
 \end{theorem}
 
 \begin{proof} (i).
 	By Definition \ref{def:wl} and the definition of the weak
 	$\varepsilon$-lower relation, $x_{0}\notin W_{l}^{\varepsilon}(K)$ if and
 	only if there exists $y_0\in K$ such that
 	$F(x_{0})\subseteq F(y_0)+\inv C-\varepsilon e$.   It follows from Lemma
 	\ref{lem:strict}(ii)  that
 	$\xi(y_0,x_{0})=G_{e}(F(y_0),F(x_{0}))<-\varepsilon$, and hence
 	$\Theta(x_{0})\le\xi(y_0,x_{0})<-\varepsilon$. Conversely, if
 	$\Theta(x_{0})<-\varepsilon$, then there exists $y'\in K$ with
 	$\xi(y',x_{0})<-\varepsilon$, and Lemma \ref{lem:strict}(i) gives
 	$F(x_{0})\subseteq-\varepsilon e+F(y')+\inv C$, so that
 	$x_{0}\notin W_{l}^{\varepsilon}(K)$. Hence
 	\eqref{eq:perturbation-scalarization} holds.
 	
 	(ii). By \eqref{eq:perturbation-scalarization} with $\varepsilon=0$,
 	$W_{l}(K)=\{x\in K:\Theta(x)\ge 0\}$.   It follows from  Theorem
 	\ref{thm:gap}(b)  that  $W_{l}(K)=   \{x\in K:\Theta(x)=0\}$. Moreover, by
 	\eqref{eq:perturbation-scalarization},
 	\[
 	\bigcap_{\varepsilon>0}W_{l}^{\varepsilon}(K)
 	=\{x\in K:\Theta(x)\ge-\varepsilon,\ \forall\varepsilon>0\}
 	=\{x\in K:\Theta(x)\ge 0\} = W_{l}(K).
 	\]
 	Then we get that   \eqref{eq:perturbation-iii} holds.
 	
 	(iii). Suppose, on the contrary, that there exist $\delta_{0}>0$, a sequence
 	$\{\varepsilon_{n}\}_{n\in\N}\subseteq(0,\infty)$ with
 	$\varepsilon_{n}\to 0$ and points $x_{n}\in W_{l}^{\varepsilon_{n}}(K)$
 	such that
 	\begin{equation}\label{eq:perturbation-contra}
 		d(x_{n},W_{l}(K))\ge\delta_{0},\qquad \forall n\in\N.
 	\end{equation}
 	Since $K$ is compact, passing to a subsequence we may assume that
 	$x_{n}\to x_{0}\in K$. By \eqref{eq:perturbation-scalarization},
 	$\Theta(x_{n})\ge-\varepsilon_{n}$ for every $n\in\N$. Since $\Theta$ is
 	continuous (Theorem \ref{thm:gap}(c)),
 	\begin{equation}\label{eq:perturbation-limit}
 		\Theta(x_{0})=\lim_{n\to\infty}\Theta(x_{n})
 		\ge-\lim_{n\to\infty}\varepsilon_{n}=0.
 	\end{equation}
 	By \eqref{eq:perturbation-iii} (or Theorem \ref{thm:gap}(b)), this means
 	that $x_{0}\in W_{l}(K)$. Consequently,
 	\[
 	d(x_{n},W_{l}(K))\le d(x_{n},x_{0})\to 0,
 	\]
 	which contradicts \eqref{eq:perturbation-contra}. Hence (iii) holds.
 	
 	(iv). Let $U\subseteq K$ be an open set with $W_{l}(K)\subseteq U$. Since
 	$W_{l}(K)$ is compact (Theorem \ref{thm:wl-existence}) and $K\setminus U$ is
 	closed, there exists $\delta>0$ such that
 	$\{x\in K:d(x,W_{l}(K))<\delta\}\subseteq U$. By (iii), there exists
 	$\varepsilon_{0}>0$ such that $W_{l}^{\varepsilon}(K)\subseteq\{x\in
 	K:d(x,W_{l}(K))<\delta\}$ for every $\varepsilon\in(0,\varepsilon_{0})$.
 	Hence $\mathcal{W}(\varepsilon)\subseteq U$ for every
 	$\varepsilon\in(0,\varepsilon_{0})$, which proves that $\mathcal{W}$ is
 	upper semicontinuous at $\varepsilon=0$. This completes the proof.
 \end{proof}

 \subsection{A set-valued Ekeland variational principle}
 
 In this subsection, let $(X,d)$ be a complete metric space, let
 $K\subseteq X$ be a nonempty closed set, and let $F:K\rightrightarrows Y$ be
 a set-valued mapping.   We shall use the following
 classical result.
 
 \begin{lemma}[Ekeland's variational principle; see \cite{Ekeland1979} and {\cite[Lemma 3.13]{Phelps1993}}]\label{thm:classical-ekeland}
 	Let $(X,d)$ be a complete metric space and let $f:X\to\R\cup\{+\infty\}$ be
 	a proper, lower semicontinuous and bounded below function. Then, for every
 	$\varepsilon>0$ and every $x_{0}\in\dom f$, there exists
 	$\bar{x}\in X$ such that:
 	\begin{itemize}
 		\item[(i)] $f(\bar{x})+\varepsilon\, d(x_{0},\bar{x})\le f(x_{0})$;
 		\item[(ii)] $f(\bar{x})<f(x)+\varepsilon\, d(x,\bar{x})$ for all
 		$x\in X$ with $x\neq\bar{x}$.
 	\end{itemize}
 \end{lemma}
 
 The following two lemmas prepare the scalarization step.
 
 \begin{lemma}\label{lem:translation}
 	Let $y\in Y$ and $e\in-\inv C$. Then there exists $\beta_{0}\in\R$ such that
 	$$
 	y\notin\beta e+\inv C,\qquad \forall\beta\le\beta_{0}.
 	$$
 \end{lemma}
 
 \begin{proof}
 	Suppose, on the contrary, that for every $n\in\N$ there exists
 	$\beta_{n}\le-n$ such that $y\in\beta_{n}e+\inv C$. Then there exist
 	$u_{n}\in\inv C$ with $y=\beta_{n}e+u_{n}$, i.e.,
 	\begin{equation}\label{eq:translation-scale}
 		\frac{u_{n}}{-\beta_{n}}=\frac{y}{-\beta_{n}}+e .
 	\end{equation}
 	It is clear that $\tfrac{u_{n}}{-\beta_{n}}\in\inv C\subseteq C$, and
 	since $\beta_{n}\to-\infty$, the right-hand side of
 	\eqref{eq:translation-scale} tends to $e$. As $C$ is closed, we obtain
 	$e\in C$. But $e\in-\inv C\subseteq-C$, and so $e\in C\cap(-C)=\{0\}$, which
 	contradicts $e\in-\inv C$ (hence $e\neq 0$). This completes the proof.
 \end{proof}
 
 \begin{lemma}\label{lem:bounded-below}
 	Let $K$ be a nonempty set and let $F:K\rightrightarrows Y$ be a set-valued
 	mapping with nonempty values. Assume that
 	$F(K):=\bigcup_{x\in K}F(x)$ is $C$-bounded, and let $x\in K$. Then
 	\begin{equation}\label{eq:bounded-below}
 		\inf_{y\in K}G_{e}(F(y),F(x))>-\infty.
 	\end{equation}
 \end{lemma}
 
 \begin{proof}
 	Since $F(K)$ is $C$-bounded and $-e\in\inv C$, there exists
 	$\alpha\in\R$ such that
 	\begin{equation}\label{eq:bounded-below-containment}
 		F(K)\subseteq\alpha e+C .
 	\end{equation}
 	Indeed, the set $-e+C$ is a neighborhood of $0$ in $Y$, and so there is
 	$t>0$ with $F(K)\subseteq t(-e+C)+C=-te+C$; take $\alpha=-t$. Suppose, on
 	the contrary, that $\inf_{y\in K}G_{e}(F(y),F(x))=-\infty$. Then for every
 	$\beta\in\R$ there exists $y_{\beta}\in K$ such that
 	$G_{e}(F(y_{\beta}),F(x))<\beta-\alpha$. By Lemma \ref{lem:strict}(i) and
 	\eqref{eq:bounded-below-containment}, we obtain
 	\begin{equation}\label{eq:bounded-below-shrinking}
 		F(x)\subseteq(\beta-\alpha)e+F(y_{\beta})+\inv C
 		\subseteq(\beta-\alpha)e+\alpha e+C+\inv C
 		\subseteq \beta e+\inv C.
 	\end{equation}
 	Due to $F(x)\neq\emptyset$, fix
 	$v\in F(x)$. Then \eqref{eq:bounded-below-shrinking} yields
 	$v\in\beta e+\inv C$ for every $\beta\in\R$, which contradicts Lemma
 	\ref{lem:translation}. Hence \eqref{eq:bounded-below} holds.
 \end{proof}
 
 \begin{theorem}[set-valued Ekeland variational
 	principle]\label{thm:evp}
 	Let $(X,d)$ be a complete metric space, let $K\subseteq X$ be a nonempty
 	closed set, let $F:K\rightrightarrows Y$ be a set-valued mapping and let
 	$e\in-\inv C$. Assume that:
 	\begin{itemize}
 		\item[(H1)] $F(x)$ is nonempty and $C$-sequentially compact for every
 		$x\in K$;
 		\item[(H2)] $F$ is $C$-u.s.c.\ on $K$;
 		\item[(H3)] $F(K):=\bigcup_{x\in K}F(x)$ is $C$-bounded.
 	\end{itemize}
 	Then, for every $\varepsilon>0$ and every $x_{0}\in K$, there exists
 	$\bar{x}\in K$ such that:
 	\begin{itemize}
 		\item[(i)] $F(x_{0})\subseteq F(\bar{x})-\varepsilon\, d(x_{0},\bar{x})e+C$;
 		\item[(ii)] for every $x\in K$ with $x\neq\bar{x}$,
 		\begin{equation}\label{eq:evp-ii}
 			F(\bar{x})\nsubseteq F(x)-\varepsilon\, d(x,\bar{x})e+C .
 		\end{equation}
 	\end{itemize}
 \end{theorem}
 
 \begin{proof}  Fix $\varepsilon>0$ and
 	$x_{0}\in K$, and define $f:K\to\R$ by
 	\begin{equation}\label{eq:evp-f}
 		f(x):=G_{e}(F(x),F(x_{0})),\qquad x\in K.
 	\end{equation}
 	By (H1), Remark \ref{rem:basic-facts}(a) and Lemma
 	\ref{lem:Ge-basic}(iii), $f$ is real-valued on $K$. 
 	By Lemma \ref{lem:Ge-basic}(ii), $f(x_{0})=G_{e}(F(x_{0}),F(x_{0}))=0$, so
 	that $f$ is proper. By (H3) and Lemma \ref{lem:bounded-below}, $f$ is bounded below on $K$. Moreover, it follows from (H1), (H2) and Lemma
 	\ref{lem:lsc}  that   $f$ is lower
 	semicontinuous on $K$. Since $(K,d)$ is a complete metric space (as a closed
 	subset of the complete metric space $(X,d)$), Lemma
 	\ref{thm:classical-ekeland} yields  a point $\bar{x}\in K$ such that
 	\begin{equation}\label{eq:evp-a}
 		f(\bar{x})+\varepsilon\, d(x_{0},\bar{x})\le f(x_{0})
 	\end{equation}
 	and
 	\begin{equation}\label{eq:evp-b}
 		f(\bar{x})<f(x)+\varepsilon\, d(x,\bar{x}),\qquad
 		\forall x\in K,\ x\neq\bar{x}.
 	\end{equation}
 	
 	We first prove (i). By \eqref{eq:evp-a} and $f(x_{0})=0$, we have
 	\[
 	G_{e}(F(\bar{x}),F(x_{0}))=f(\bar{x})\le-\varepsilon\, d(x_{0},\bar{x}).
 	\]
 	Since $F(\bar{x})$ is $C$-sequentially compact, it is $C$-closed (Remark
 	\ref{rem:basic-facts}(a)), and Lemma \ref{lem:Ge-basic}(i) gives
 	\[
 	F(x_{0})\subseteq-\varepsilon\, d(x_{0},\bar{x})e+F(\bar{x})+C
 	=F(\bar{x})-\varepsilon\, d(x_{0},\bar{x})e+C.
 	\]

 	Next, we prove (ii). Suppose, on the contrary, that there exists
 	$x\in K$ with $x\neq\bar{x}$ such that
 	\[
 	F(\bar{x})\subseteq F(x)-\varepsilon\, d(x,\bar{x})e+C
 	=-\varepsilon\, d(x,\bar{x})e+F(x)+C .
 	\]
 	By Lemma \ref{lem:Ge-basic}(i), this yields
 	\begin{equation}\label{eq:evp-ge}
 		G_{e}(F(x),F(\bar{x}))\le-\varepsilon\, d(x,\bar{x}).
 	\end{equation}
 	By Lemma \ref{lem:triangle} and \eqref{eq:evp-ge}, we obtain
 	\[
 	f(x)=G_{e}(F(x),F(x_{0}))
 	\le G_{e}(F(x),F(\bar{x}))+G_{e}(F(\bar{x}),F(x_{0}))
 	\le-\varepsilon\, d(x,\bar{x})+f(\bar{x}),
 	\]
 	that is, $f(\bar{x})\ge f(x)+\varepsilon\, d(x,\bar{x})$, which contradicts
 	\eqref{eq:evp-b}. Hence (ii) holds. This completes the proof.
 \end{proof}
 
 \begin{remark}\label{rem:evp}
 	Various set-valued and vector Ekeland-type variational principles have been
 	established in the literature; see, e.g., \cite{ha2005,khanh2011,qiu2013,tammer1992,
 		chen2005} and the references therein. In Theorem \ref{thm:evp}, the
 	perturbation term acts in a fixed direction $e\in-\inv C$, scaled by the
 	metric distance, and the assumptions involve only the $C$-upper
 	semicontinuity of $F$ together with the $C$-sequential compactness of its
 	values. The proof is obtained by scalarizing the objective through the
 	functional $G_{e}$, in the spirit of \cite{han2025}.
 \end{remark}
 
 As an application of Theorem \ref{thm:evp}, we obtain the existence of
 approximate weak $l$-minimal solutions for set optimization problems over
 bounded constraint sets.
 
 \begin{theorem}\label{thm:approx}
 	Let $(X,d)$ be a complete metric space and let $K\subseteq X$ be a nonempty
 	closed set. Let $F:K\rightrightarrows Y$ be a set-valued mapping and
 	$e\in-\inv C$. Assume that (H1)--(H3) of Theorem \ref{thm:evp} hold and that:
 	\begin{itemize}
 		\item[(H4)] $K$ is bounded.
 	\end{itemize}
 	Then, for every $\varepsilon>0$, the approximate weak $l$-minimal solution
 	set $W_{l}^{\varepsilon}(K)$ is nonempty.
 \end{theorem}
 
 \begin{proof}
 	Let $\varepsilon>0$. If $\operatorname{diam}(K)>0$, set
 	$\theta:=\operatorname{diam}(K)$; otherwise set $\theta:=1$. By (H4),
 	$\theta<+\infty$. Define
 	$\varepsilon':=\varepsilon/\theta$. Fix an arbitrary $x_{0}\in K$. By
 	Theorem \ref{thm:evp} (applied with the parameter $\varepsilon'$), there
 	exists $\bar{x}\in K$ such that
 	\begin{equation}\label{eq:approx-ii}
 		F(\bar{x})\nsubseteq F(x)-\varepsilon'\, d(x,\bar{x})e+C,
 		\qquad \forall x\in K,\ x\neq\bar{x}.
 	\end{equation}
 	We claim that $\bar{x}\in W_{l}^{\varepsilon}(K)$. Suppose, on the contrary,
 	that $\bar{x}\notin W_{l}^{\varepsilon}(K)$. Then there exists
 	$y_{0}\in K$ such that $F(y_{0})\ll_{\varepsilon}^{l}F(\bar{x})$, i.e.,
 	\begin{equation}\label{eq:approx-inclusion}
 		F(\bar{x})\subseteq F(y_{0})+\inv C-\varepsilon e \subseteq F(y_{0})+ C-\varepsilon e.
 	\end{equation}
 	
 	Assume first that $y_{0}\neq\bar{x}$.   Due to $d(y_{0},\bar{x})\le\operatorname{diam}(K)\le\theta$ and
 	$\varepsilon'=\varepsilon/\theta$,  we have $\varepsilon'd(y_{0},\bar{x})\le\varepsilon$.  It follows   that $(\varepsilon'd(y_{0},\bar{x})-\varepsilon)e\in C$, and so $-\varepsilon e\in-\varepsilon'd(y_{0},\bar{x})e+C$.
 	Hence, it is clear that
 	\begin{equation}\label{eq:approx-sandwich}
 		F(y_{0})+C-\varepsilon e\subseteq F(y_{0})+C-\varepsilon'd(y_{0},\bar{x})e .
 	\end{equation}
 	Combining \eqref{eq:approx-inclusion} and
 	\eqref{eq:approx-sandwich}, we obtain
 	\[
 	F(\bar{x})\subseteq F(y_{0})-\varepsilon'd(y_{0},\bar{x})e+C,
 	\]
 	which contradicts \eqref{eq:approx-ii}.
 	
 	Assume now that $y_{0}=\bar{x}$. Then \eqref{eq:approx-inclusion} reads
 	$F(\bar{x})\subseteq F(\bar{x})+\inv C-\varepsilon e$, and Lemma
 	\ref{lem:strict}(ii) (applied with $r=-\varepsilon$) gives
 	$G_{e}(F(\bar{x}),F(\bar{x}))<-\varepsilon<0$, which contradicts Lemma
 	\ref{lem:Ge-basic}(ii). Hence in both cases we reach a contradiction, and so
 	$\bar{x}\in W_{l}^{\varepsilon}(K)$. This completes the proof.
 \end{proof}
 
 \begin{remark}
 	Theorem \ref{thm:approx} shows that, under the assumptions (H1)--(H4),
 	approximate weak $l$-minimal solutions of (SOP) exist at every perturbation
 	level $\varepsilon>0$, even though the constraint set $K$ is merely closed
 	and bounded (not necessarily compact).
 \end{remark}

 Next, we use Theorem \ref{thm:evp} to obtain existence of efficient points for a partial order induced by $G_{e}$ (Theorem \ref{thm:efficient}).

 \begin{definition}\label{def:partial-order}
 	Let $F:K\rightrightarrows Y$ be a set-valued mapping with nonempty values
 	and let $e\in-\inv C$. For $\varepsilon>0$, define a binary relation
 	$\preceq_{\varepsilon}$ on $K$ by
 	\begin{equation}\label{eq:partial-order}
 		x\preceq_{\varepsilon}y
 		\ \Longleftrightarrow\ G_{e}(F(x),F(y))+\varepsilon\, d(x,y)\le 0,
 		\qquad x,y\in K.
 	\end{equation}
 \end{definition}
 
 \begin{lemma}\label{lem:partial-order}
 	Assume that $F(x)$ is nonempty and $C$-sequentially compact for every
 	$x\in K$. Then $\preceq_{\varepsilon}$ is a partial order on $K$.
 \end{lemma}
 
 \begin{proof}
 	(i) \textit{Reflexivity.} By Lemma \ref{lem:Ge-basic}(ii),
 	$G_{e}(F(x),F(x))=0$, and so
 	$G_{e}(F(x),F(x))+\varepsilon\, d(x,x)=0\le 0$, i.e., $x\preceq_{\varepsilon}x$.
 	
 	(ii) \textit{Transitivity.} Let $x\preceq_{\varepsilon}y$ and
 	$y\preceq_{\varepsilon}z$. By Lemma \ref{lem:triangle} and the triangle
 	inequality for $d$,
 	\begin{align*}
 		G_{e}(F(x),F(z))+\varepsilon\, d(x,z)
 		&\le G_{e}(F(x),F(y))+G_{e}(F(y),F(z))+\varepsilon(d(x,y)+d(y,z))\\
 		&=\big[G_{e}(F(x),F(y))+\varepsilon\, d(x,y)\big]
 		+\big[G_{e}(F(y),F(z))+\varepsilon\, d(y,z)\big]
 		\le 0.
 	\end{align*}
 	Hence $x\preceq_{\varepsilon}z$.
 	
 	(iii) \textit{Antisymmetry.} Let $x\preceq_{\varepsilon}y$ and
 	$y\preceq_{\varepsilon}x$. Then
 	\[
 	G_{e}(F(x),F(y))+\varepsilon\, d(x,y)\le 0,\qquad
 	G_{e}(F(y),F(x))+\varepsilon\, d(x,y)\le 0.
 	\]
 	Adding the two inequalities, we get
 	\[
 	G_{e}(F(x),F(y))+G_{e}(F(y),F(x))+2\varepsilon\, d(x,y)\le 0.
 	\]
 	By the assumption on $F$ and Lemma \ref{lem:sum-nonnegative},
 	$G_{e}(F(x),F(y))+G_{e}(F(y),F(x))\ge 0$, and so
 	$2\varepsilon\, d(x,y)\le 0$, i.e., $d(x,y)=0$, which gives $x=y$. This
 	completes the proof.
 \end{proof}
 
 \begin{definition}\label{def:efficient-point}
 	Let $(K,\preceq_{\varepsilon})$ be as in Definition
 	\ref{def:partial-order}. An element $x_{0}\in K$ is called an efficient
 	point of $K$ with respect to $\preceq_{\varepsilon}$ if there is no
 	$y\in K$ with $y\neq x_{0}$ and $y\preceq_{\varepsilon}x_{0}$.
 \end{definition}
 
 \begin{theorem}\label{thm:efficient}
 	Let $(X,d)$ be a complete metric space and let $K\subseteq X$ be a nonempty
 	closed set. Let $F:K\rightrightarrows Y$ be a set-valued mapping and
 	$e\in-\inv C$. Assume that (H1)--(H3) of Theorem \ref{thm:evp} hold. Then,
 	for every $\varepsilon>0$, there exists an efficient point of $K$ with
 	respect to the partial order $\preceq_{\varepsilon}$ defined in
 	\eqref{eq:partial-order}.
 \end{theorem}
 
 \begin{proof}
 	Fix $\varepsilon>0$ and an arbitrary $x_{0}\in K$. By Theorem
 	\ref{thm:evp}, there exists $\bar{x}\in K$ satisfying
 	\eqref{eq:evp-ii}. We claim that $\bar{x}$ is an efficient point of $K$
 	with respect to $\preceq_{\varepsilon}$. Suppose, on the contrary, that
 	there exists $y_{0}\in K$ with $y_{0}\neq\bar{x}$ and
 	$y_{0}\preceq_{\varepsilon}\bar{x}$, i.e.,
 	\begin{equation}\label{eq:efficient-order}
 		G_{e}(F(y_{0}),F(\bar{x}))+\varepsilon\, d(y_{0},\bar{x})\le 0.
 	\end{equation}
 	Then
 	$G_{e}(F(y_{0}),F(\bar{x}))\le-\varepsilon\, d(y_{0},\bar{x})$. Since
 	$F(y_{0})$ is $C$-sequentially compact, it is $C$-closed, and Lemma
 	\ref{lem:Ge-basic}(i) gives
 	\[
 	F(\bar{x})\subseteq-\varepsilon\, d(y_{0},\bar{x})e+F(y_{0})+C
 	=F(y_{0})-\varepsilon\, d(y_{0},\bar{x})e+C,
 	\]
 	which contradicts \eqref{eq:evp-ii}. Hence
 	$\bar{x}$ is an efficient point of $K$ with respect to
 	$\preceq_{\varepsilon}$. This completes the proof.
 \end{proof}

 \bigskip
 \noindent
 {\bf Disclosure statement}  \\
No potential conflict of interest was reported by the author(s).

 \bigskip
 \noindent
 {\bf  Data availability statement}  \\
 No data was used for the research described in the article.

\bigskip
\noindent
{\bf Acknowledgements}  \\
This work was supported by the National Natural Science Foundation of China [11801257] and the Natural Science Foundation of Jiangxi Province [20232BAB211012].

\end{document}